\documentclass[11pt,letterpaper]{article}
\usepackage[T1]{fontenc}
\usepackage{lmodern,amsmath,amssymb,amsthm,mathtools,microtype,fancyhdr,xcolor}
\usepackage{mathrsfs,needspace}
\usepackage[letterpaper,left=0.99in,right=0.99in,top=0.93in,bottom=0.93in,headheight=15pt,headsep=16pt,footskip=29pt]{geometry}
\definecolor{ink}{HTML}{19324C}
\definecolor{accent}{HTML}{006B61}
\definecolor{slate}{HTML}{465D73}
\usepackage[hypertexnames=false,colorlinks=true,urlcolor=accent,citecolor=accent,linkcolor=ink,bookmarksnumbered=true,pdftitle={Mazur rotation problem for complex Banach lattices},pdfauthor={Beata Randrianantoanina}]{hyperref}
\newcommand{\papermsc}{Primary 46B04, 46B42. Secondary 46C15, 47D03}
\newcommand{\paperkeywords}{Mazur's rotation problem, complex Banach lattices, transitivity, almost transitivity, groups of isometries, invariant Hilbert norms, maximal norms}
\hypersetup{pdfsubject={2020 Mathematics Subject Classification. \papermsc.},
            pdfkeywords={\paperkeywords}}
\newcommand{\lead}[1]{\par\smallskip\noindent{\bfseries\color{ink}#1}\enspace\ignorespaces}
\newcommand{\newsec}[2]{%
  \section[#1]{\rightskip=0pt plus .7\linewidth\parfillskip=0pt
    \hyphenpenalty=10000\exhyphenpenalty=10000\relax #1}\label{#2}}
\newcommand{\go}[2]{\par\hyperref[#1]{\textbf{\ref*{#1}}\enspace #2}\nobreak\dotfill\hyperref[#1]{\pageref*{#1}}\par}
\newcommand{\R}{\mathbb R}\newcommand{\N}{\mathbb N}
\newcommand{\Expect}{\mathbb E}
\newcommand{\one}{\mathbf1}
\DeclareMathOperator{\iso}{Iso}

\newcommand{\esssup}{\operatorname*{ess\,sup}}
\newcommand{\gr}{\mathfrak g}
\newcommand{\DD}{\mathcal D}

\newcommand{\ip}[2]{\langle #1,#2\rangle}
\newcommand{\Op}{\mathcal L}

\newtheoremstyle{tlresult}{6pt plus 1pt minus 2pt}{4pt plus 1pt minus 2pt}
 {\normalfont}{}{\bfseries\color{ink}}{.}{.5em}
 {\thmname{#1}\thmnumber{ #2}\thmnote{ \normalfont\itshape(#3)}}
\theoremstyle{tlresult}
\numberwithin{equation}{section}

\newtheorem{lemma}{Lemma}[section]
\newtheorem{theorem}[lemma]{Theorem}
\newtheorem{proposition}[lemma]{Proposition}
\newtheorem{corollary}[lemma]{Corollary}
\newtheorem{definition}[lemma]{Definition}
\newtheorem{example}[lemma]{Example}
\newtheorem{remark}[lemma]{Remark}
\newtheorem*{rotationproblem}{Mazur rotation problem}
\newtheorem*{problemMR1}{Problem MR1}
\newtheorem*{problemMR2}{Problem MR2}
\newtheorem{mainthm}[lemma]{Theorem}
\newtheorem{maincor}[lemma]{Corollary}
\makeatletter
\renewenvironment{proof}[1][\proofname]{%
 \par\pushQED{\qed}\normalfont\topsep3pt plus 1pt minus 2pt
 \trivlist\item[\hskip\labelsep\itshape #1\@addpunct{.}]\ignorespaces
}{\popQED\endtrivlist\@endpefalse}
\makeatother
\newcommand{\doi}[2]{\href{https://doi.org/#1}{#2}}
\AtBeginDocument{%
\setlength{\abovedisplayskip}{8pt plus 1pt minus 2pt}
\setlength{\belowdisplayskip}{8pt plus 1pt minus 2pt}}

\DeclareMathOperator{\is}{is}

\def\N{{\mathbf{N}}}

\def\f2{\mathbb{F}_2}
\newcommand\remove[1]{}

\newcommand{\Om}{\Omega}

\def \R {\mathbb{R}}

\def \N {\mathbb{N}}

\newcommand{\C}{\mathbb C}

\newcommand{\n}[1]{\lVert #1\rVert}

\title{\vspace*{-30pt}Mazur rotation problem for complex Banach lattices}
\author{Beata Randrianantoanina}
\date{}

\begin{document}
\maketitle
\vspace{-30pt}

\begin{abstract}
We answer Mazur's rotation problem affirmatively for separable complex Banach lattices with order-continuous norm. More generally, we prove that every transitive complex Banach lattice, separable or not, with order-continuous norm and a weak unit is linearly isometric to a Hilbert space. Moreover, we prove that the norm of every almost transitive complex Banach lattice linearly isomorphic to a Hilbert space is induced by an inner product. We show that both these results also hold for real Banach lattices with nonzero Lie algebra of rotations.

Further, we prove that every complex Banach lattice $X$ linearly  isomorphic to a Hilbert space admits an equivalent Hilbert norm invariant under all its rotations, that is, the group $\iso(X)$ is conjugate to a subgroup of the unitary group. In particular, if its given norm is maximal, it is induced by an inner product. Neither separability nor the existence of a weak unit is required for this part.
\end{abstract}
\begingroup
  \makeatletter
  \renewcommand{\@makefntext}[1]{\noindent#1}
  \makeatother
  \footnotetext[0]{\emph{2020 Mathematics Subject Classification.} \papermsc.\par\noindent
    \emph{Key words and phrases.} \paperkeywords.}
\endgroup
\vspace{-1.4em}

\section{Introduction}\label{intro}

A Banach space \(X\) is called \emph{transitive} (resp.  \emph{almost transitive}, or \emph{AT}) if for every \(x,y\) in the unit sphere \(S_X\) there exists a surjective linear isometry \(T\) of \(X\) such that \(Tx=y\) (resp.  for every \(x,y\in S_X\) and every \(\varepsilon>0\) there exists a surjective linear isometry \(T\) of \(X\) with \(\n{Tx-y}<\varepsilon\)). We call  surjective linear isometries of \(X\) \emph{rotations} and denote their group by \(\iso(X)\). By the Mazur--Ulam theorem \cite{MU} (see also \cite[Chap.~XI, \S3, Theorem~2 and footnote~1, p.~155]{B}), every surjective isometry of Banach spaces fixing zero is real linear. In the complex case we require rotations to be complex linear.

In his 1932 book \emph{Th\'eorie des op\'erations lin\'eaires}, Banach \cite[\emph{Remarques}, Chap.~XI, \S5, p.~212 of the 1979 reprint]{B} recorded the following question of S.~Mazur.

\begin{rotationproblem}
Is every infinite-dimensional separable transitive Banach space isometric to a Hilbert space?
\end{rotationproblem}

In 1938 Mazur himself \cite{Maz} gave an affirmative answer in finite dimensions. In 1962 Pe\l czy\'nski and Rolewicz \cite{PeRo} showed that separability is essential. For every uncountable set \(\Gamma\) and \(1\le p<\infty\), \(p\ne2\), the Banach lattice \(\big(\bigoplus_{\gamma\in\Gamma} L_p[0,1]\big)_p\) is transitive and is not even isomorphic to a Hilbert space (for a proof see Rolewicz \cite[Proposition~9.6.7]{Rol} and also \cite[Example~2.3]{BR}). Mazur's original problem remains open.

As pointed out by Cabello S\'anchez \cite[p.~98]{CS1997}, it is natural to consider separately the isomorphic and isometric aspects of Mazur's problem (see also \cite[Problems~1.1, 1.2, and~8.7]{FR} and \cite[\S1.1]{CFR}).
\begin{problemMR1}[The isomorphic part]\label{prob:iso}
Is every separable transitive Banach space linearly isomorphic to a Hilbert space?
\end{problemMR1}

\begin{problemMR2}[The isometric part]\label{prob:metric}
Let \(p\) be an equivalent norm on a Hilbert space \(H\). If \((H,p)\) is transitive (resp.\ almost transitive), is \(p\) necessarily induced by an inner product?
\end{problemMR2}

An affirmative answer to Problem~MR1 and to either version of Problem~MR2 would give an affirmative answer to Mazur's question. Notice that Problem~MR2, as stated in \cite[Problem~1.4]{CS1997}, has no separability assumption. Both problems remain open in general.

For the history of Mazur's rotation problem and an extensive bibliography, see \cite{CS1997,BR,CFR}. For almost transitivity in function spaces, see Greim, Jamison, and Kami\'nska \cite{GJK}.

In the present paper we answer Problem~MR1 affirmatively for complex Banach lattices with order-continuous norm, and both versions of Problem~MR2 for all complex Banach lattices. We also obtain the corresponding results for a class of real Banach lattices.

Recall that \(u\ge0\) is a \emph{weak unit} of \(X\) if the only vector disjoint from \(u\) is zero. Our main result is the following.

\begin{mainthm}\label{B}
Let \(X\) be an infinite-dimensional transitive complex Banach lattice with order-continuous norm and a weak unit. Then \(X\) is linearly isometric to a Hilbert space.
\end{mainthm}

No separability assumption is made in Theorem~\ref{B}. We note that the transitive example of Pe\l czy\'nski and Rolewicz does not have a weak unit.

Every nonzero separable Banach lattice has a weak unit. Moreover, reflexive Banach lattices and separable Banach function ideals have order-continuous norm (see \S\ref{functionideals}). Thus Theorem~\ref{B} and Mazur's finite-dimensional result \cite{Maz} immediately imply the following corollary.

\begin{maincor}\label{C}
\mbox{}\vspace{-.6em}
\begin{enumerate}
\renewcommand{\labelenumi}{\textup{(\roman{enumi})}}
\item Every separable transitive complex Banach lattice with order-continuous norm is isometric to a Hilbert space. In particular, this holds for every separable reflexive transitive complex Banach lattice.
\item Let \((\Omega,\Sigma,\mu)\) be an arbitrary measure space (we do not require that $\mu$ is   finite or even
 \(\sigma\)-finite, see \S\ref{functionideals}). Every separable transitive complex Banach function ideal on \((\Omega,\Sigma,\mu)\) is isometric to a Hilbert space. In particular, this applies to separable transitive complex K\"othe--Banach spaces. 
\end{enumerate}
\end{maincor}

For Problem MR2 we have the following result.

\begin{maincor}\label{D}
Every almost transitive complex Banach lattice linearly isomorphic to a Hilbert space is isometric to a Hilbert space.
\end{maincor}

Neither separability nor the existence of a weak unit is assumed in Corollary~\ref{D}.

We give two proofs of Corollary~\ref{D}. The first uses the criterion of Proposition~\ref{recover}, which also yields Theorem~\ref{B}. In the second we find an equivalent Hilbert norm invariant under all rotations. The main step is the following result, for which we need  some notation.

For \(a\in L_\infty(\mu)\) write \(M_ax=ax\). We call \(M_a\) a \emph{unimodular multiplier} if \(|a|=1\) almost everywhere. By \(T^*\) we denote the adjoint of $T$ with respect to the standard inner product on \(L_2(\Om,\mu;\C)\). 

\begin{mainthm}\label{invariantthm}
Let \((\Om,\Sigma,\mu)\) be a nonzero \(\sigma\)-finite measure space and let \(H=L_2(\Om,\mu;\C)\) with its standard norm \(\n{\cdot}_2\). Let \(G\) be a uniformly bounded group of invertible complex linear operators on \(H\) containing all unimodular multipliers. Put \(K=\sup_{T\in G}\n T_{2\to2}\). Then there exists a measurable function \(w\) such that
\begin{equation}\label{eq:unitaryweight}
 K^{-2}\le w\le K^2\quad\text{almost everywhere},\qquad
 T^*M_wT=M_w\quad(T\in G).
\end{equation}
In particular, \(G\) preserves the equivalent Hilbert norm
\(h(x)=\big(\int_\Om |x|^2w\,d\mu\big)^{1/2}\).
\end{mainthm}

In fact, \(M_{\sqrt w}\) conjugates \(G\) to a subgroup of the unitary group of \((H,\n{\cdot}_2)\) (Remark~\ref{similar}).

Our approach goes back to Lumer's study of isometries of complex function spaces \cite{L1,L2}. This method can  be extended only to some real lattices. To explain this, recall that the \emph{Lie algebra of the rotation group} of a real or complex Banach space \(X\) is defined by
\begin{equation}\label{eq:lieintro}
 \gr(X)=\{B\in\Op(X):e^{tB}\in\iso(X)\text{ for every }t\in\R\},
\end{equation}
where \(\Op(X)\) denotes the space of bounded linear operators on \(X\). It is a real Lie algebra with bracket \([B,C]=BC-CB\) (Lemma~\ref{off}).

On a complex Banach lattice, \(iP\in\gr(X)\) for every band projection \(P\), since \(e^{itP}=I-P+e^{it}P\) preserves modulus. In particular, \(iI\in\gr(X)\) and thus \(\gr(X)\) is never zero for a complex Banach space $X$. On a real Banach space \(\gr(X)\) can be zero (see \S\ref{numsec}, following Lemma~\ref{num}). We prove the analogues of Theorem~\ref{B} and Corollaries~\ref{C} and~\ref{D} for real Banach lattices $X$ such  that \(\gr(X)\) contains at least  one  nonzero operator.

\begin{mainthm}\label{Br}
\mbox{}\vspace{-.6em}
\begin{enumerate}
\renewcommand{\labelenumi}{\textup{(\roman{enumi})}}
\item Let \(X\) be an infinite-dimensional transitive real Banach lattice with order-continuous norm, a weak unit, and \(\gr(X)\ne\{0\}\). Then \(X\) is linearly isometric to a Hilbert space.
\item Every separable transitive real Banach lattice \(X\) with order-continuous norm and \(\gr(X)\ne\{0\}\) is isometric to a Hilbert space.
\item Let \(X\) be an almost transitive real Banach lattice with \(\gr(X)\ne\{0\}\). If \(X\) is linearly isomorphic to a Hilbert space, then it is isometric to a Hilbert space.
\end{enumerate}
\end{mainthm}

In (iii) neither separability nor the existence of a weak unit is assumed.

Readers interested only in the complex case may omit the real case in the proof of Lemma~\ref{comm}. They may also skip the direct proof of Corollary~\ref{D} in Section~\ref{almost} on a first reading. Indeed, the invariant Hilbert norm of Theorem~\ref{allcomplex} is constant on each orbit, hence on the entire unit sphere by almost transitivity.

In \cite{real} we use different methods to treat the case of real Banach lattices with \(\gr(X)=\{0\}\), excluded by the hypothesis of Theorem~\ref{Br}. We first prove a representation theorem for rotations. For a nonzero Banach space \(X\) we define the \emph{isometry separation constant} by
\[
 \is(X)=\inf\{\n{T-S}:T,S\in\iso(X),\ T\ne S\},
\]
where \(\n{T-S}\) denotes the operator norm.

\begin{mainthm}[{\cite[Theorem~1.1]{real}}]\label{finiteDPO}
Let \(X\) be a nonzero uniformly convex and uniformly smooth real Banach lattice. Suppose that \(\delta=\is(X)>0\) and put \(N=\lfloor36/\delta^2\rfloor\). Then every \(T\in\iso(X)\) is a sum of at most \(N\) contractive disjointness-preserving operators \(L_j\) on \(X\). Moreover, they may be chosen so that
\[
              \Big\|\bigvee_{j=1}^N |L_j x|\Big\|_X\le\|x\|_X\qquad(x\in X).
\]
\end{mainthm}

Here \(\bigvee\) denotes the lattice supremum. Neither separability nor the existence of a weak unit is assumed.

For Mazur's rotation problem we obtain the following results.

\begin{mainthm}[{\cite[Theorem~1.2]{real}}]\label{real:transitive}
Every separable reflexive transitive real Banach lattice is linearly isometric to a Hilbert space.
\end{mainthm}

\begin{mainthm}[{\cite[Theorem~1.3]{real}}]\label{real:almost-transitive}
Every almost transitive real Banach lattice linearly isomorphic to a Hilbert space is isometric to a Hilbert space. No separability assumption is required.
\end{mainthm}

The proof of Theorem~\ref{real:transitive} uses Theorem~\ref{finiteDPO} directly. For Theorem~\ref{real:almost-transitive} we use a simultaneous representation of the rotations in a countable subgroup of \(\iso(X)\), deduced in \cite[Lemma~7.1]{real} from \cite[Proposition~5.5]{real}.

The methods of \cite{real} build on work of Kalton and Wood \cite{KW}, Kalton \cite{K84,K93,K}, Kalton and the author \cite{KRnote,KR}, and the author \cite{Diss,Ra}.

A norm on a Banach space $X$ is called \emph{maximal} if no equivalent norm has a strictly larger group of rotations. For \(1<p<\infty\), \(p\ne2\), Dilworth and the author \cite[Theorem~3.9]{DR} constructed a continuum of equivalent maximal norms on \(\ell_p\) whose rotation groups are pairwise nonconjugate in \(\mathrm{GL}(\ell_p)\).

Ferenczi and Rosendal \cite[Problem~8.7]{FR} asked whether every equivalent maximal norm on a Hilbert space is induced by an inner product. In \cite{Lat} we give an affirmative answer for lattice norms. The complex case of the following theorem also follows from Theorem~\ref{allcomplex} in the present paper.

\begin{theorem}[{\cite[Theorem~1]{Lat}}]\label{thm:lattice}
Let \(X\) be a real or complex Banach lattice linearly isomorphic to a Hilbert space. Then there exists an equivalent Hilbert norm on \(X\) invariant under every member of \(\iso(X)\). In particular, if the given norm of \(X\) is maximal, then it is induced by an inner product. No separability assumption is required.
\end{theorem}

The main step in \cite{Lat} is a real counterpart of Theorem~\ref{invariantthm} in which the group need only contain all changes of sign.

\begin{theorem}[{\cite[Theorem~2]{Lat}}]\label{thm:signs}
Let \(\mu\) be a finite Borel measure on \(\Omega=\{0,1\}^{\N}\), allowing completion and atoms. Let \(G\) be a group of real linear operators on \(L_2(\mu)\) containing multiplication by every measurable sign. Suppose that \(\sup_{T\in G}\n{T}_{2\to2}\le K\), where \(K\ge1\). Then there exists a measurable function \(w\) on \(\Omega\) such that
\[
 K^{-4}\le w\le K^4\quad\text{a.e.},\qquad
 \int_\Omega |Tf|^2 w\,d\mu=\int_\Omega |f|^2w\,d\mu
 \quad(T\in G,\ f\in L_2(\mu)).
\]
\end{theorem}

\subsection*{Content of the paper}
\pdfbookmark[2]{Content of the paper}{TLcontent}

In Section~\ref{where} we recall preliminaries on Banach lattices, rotations, and numerical range.

In Section~\ref{algebra} we assume that \(X\) has order-continuous norm. We prove  that, if $ X$ is a complex Banach lattice, then whenever a band projection \(P\) that commutes with every \(B\in\gr(X)\),  then so does \(T^{-1}PT\) for every rotation \(T\).  Over the reals we obtain the same conclusion using convex transitivity of $X$ and the assumption that \(\gr(X)\ne\{0\}\) (see Lemma~\ref{comm}). Further, we show in the last part of Lemma~\ref{comm},  that if \(X\) is transitive and has a weak unit, then can be only \(P=0\) or \(P=I\). This is very important for future use.

In Section~\ref{ratios} we use a weak unit to represent \(X\) as a function ideal. For each positive simple function \(f\) bounded away from zero, choose a positive norming functional \(\phi_f\) with \(\n{\phi_f}=\n f\) and \(\phi_f(f)=\n f^2\) and put \(p_f=\phi_f/f\). The key observation is that the band projection corresponding to \(\{p_f>p_g\}\) commutes with every \(B\in\gr(X)\) (Lemma~\ref{compare}). To show that all the \(p_f\) coincide, it suffices to prove that every band projection \(P\) commuting with \(\gr(X)\) satisfies
\[
                  \n x^2=\n{Px}^2+\n{(I-P)x}^2\qquad(x\in X).
\]
A quadratic estimate and a telescoping argument then give \(p_f=p_g\) and hence the Hilbert space norm (Lemma~\ref{quadratic} and Proposition~\ref{recover}).

For Theorems~\ref{B} and~\ref{Br}(i) the identity is immediate, since Lemma~\ref{comm} implies that the only band projections commuting with \(\gr(X)\) are \(0\) and \(I\). For Corollary~\ref{D} and Theorem~\ref{Br}(iii) the orbits need only be dense. In Section~\ref{almost} we consider the sums \(\sum_j\n{P_jx}^2\) over finite partitions of the identity by such projections. The isomorphism with a Hilbert space gives uniform bounds on these sums for \(x\in S_X\). Almost transitivity makes their supremum and infimum constant on \(S_X\), which yields the same identity (Lemma~\ref{partitions}). Lemma~\ref{sep} allows us to dispense with the weak unit assumption.

In Section~\ref{invsec} we apply Lemma~\ref{mixed} to an auxiliary \(G\)-invariant norm on complex \(L_2\). 
In Section~\ref{abstractsec}, inspired by an idea from \cite{FH}, we first make disjoint vectors orthogonal in an equivalent inner product. We then use the bounds from Theorem~\ref{invariantthm} and compactness to obtain a single inner product invariant under all rotations (see Theorem~\ref{allcomplex}).

{\bf AI Disclosure.} The author used ChatGPT Astra 6.3 intensively during the work on this project. Astra 6.3 was used to do most of the computations, including conceptual computations, within the paper. However, the overall direction of this study, including ideas of how to overcome roadblocks along the way and providing most of the relevant literature, is due to the author. She found Astra 6.3 to be an excellent tool to explore various possible approaches to the problems, but at no point of this research has AI ``taken over''~-- it required multiple prompts and suggestions on what directions to investigate. AI has suggested some, but not most, of the bibliographical references. It was also helpful, but not independent, in writing and editing the text of the paper. Overall, I acknowledge that the use of the AI tool has sped up my work on this project significantly, but my role was not reduced to just writing one prompt and obtaining the answer the next morning~-- research on this project required long ``discussions'' with the AI model and a lot of mathematical ideas from the author. In particular, the main methods used in this project build on prior work of the author. I take full responsibility for the content of this paper.

{\bf Acknowledgements.} The author gratefully acknowledges partial support of this work by a grant of access to OpenAI models through the ChatGPT for Academic Researchers program.

\hypertarget{guide}{}\subsection*{Contents}
\go{intro}{Introduction}
\go{where}{Preliminaries on Banach lattices and rotations}
\go{algebra}{The commutant of the Lie algebra}
\go{ratios}{Norming functionals and the proofs of Theorems~\ref*{B} and~\ref*{Br}(i)--(ii)}
\go{almost}{Almost transitivity and the proofs of Corollary~\ref*{D} and Theorem~\ref*{Br}(iii)}
\go{invsec}{An invariant Hilbert norm on complex \(L_2\) and the proof of Theorem~\ref*{invariantthm}}
\go{abstractsec}{Invariant Hilbert norms on complex Banach lattices}
\hyperref[refs]{References}\dotfill\pageref{refs}

\newsec{Preliminaries on Banach lattices and rotations}{where}
For terminology and standard facts about Banach lattices we refer to Lindenstrauss and Tzafriri \cite{LT}, Luxemburg and Zaanen \cite{LZ}, Aliprantis and Burkinshaw \cite{AB}, and Meyer-Nieberg \cite{MN}. We use the same notation for real and complex spaces. Unless otherwise indicated, the Banach spaces under consideration are assumed to be nonzero.

\subsection{Isometric characterization of Hilbert spaces}

We recall the well-known characterization of inner product norms due to Jordan and von Neumann \cite{JvN} (see also \cite[\S1, (1.1)]{Am}). A real or complex Banach space \(X\) is isometric to a Hilbert space if and only if its norm satisfies the \emph{parallelogram law}
\[
 \|x+y\|^2+\|x-y\|^2=2\|x\|^2+2\|y\|^2\qquad(x,y\in X).
\]

\subsection{Bands and function representations}\label{functionideals}
\begin{definition}[Ideals, bands, and band projections]
Vectors \(x,y\) are \emph{disjoint}, written \(x\perp y\), if \(|x|\wedge|y|=0\). An \emph{ideal} is a linear subspace \(J\) containing every \(x\) for which \(|x|\le |y|\) for some \(y\in J\). Write \(S^d\) for the set of vectors disjoint from every member of \(S\). Then \(S^{dd}\) is the \emph{band generated by \(S\)}. The band \(\{u\}^{dd}\) is the \emph{principal band} generated by \(u\). A positive vector \(u\) is a \emph{weak unit} if \(\{u\}^{dd}=X\), i.e., if \(x\perp u\) implies \(x=0\).

A band \(J\) is a \emph{projection band} if \(X=J\oplus J^d\). The projection \(P_J\) onto \(J\) with kernel \(J^d\) is the \emph{band projection} onto \(J\). Equivalently, the band projections are the idempotents \(P\) with \(0\le P\le I\) \cite[Theorem~1.44]{AB}. Thus \(P\) and \(I-P\) are contractive, and \(I-2P\) is a rotation. Indeed, it acts as \(-I\) on \(PX\) and as \(I\) on \((I-P)X\), so that \(|(I-2P)x|=|x|\).

The norm is \emph{order continuous} if \(x_\alpha\downarrow0\) implies \(\n{x_\alpha}\to0\). Here the index may run through a directed set.
\end{definition}

Recall that every nonzero separable Banach lattice has a weak unit \cite[Corollary~1.28]{PR} and every reflexive Banach lattice has order-continuous norm \cite[Theorem~1.b.16]{LT}.

By a \emph{Banach function ideal} on \((\Omega,\Sigma,\mu)\) we mean a Banach space \(X\) of measurable functions modulo equality almost everywhere with the following property. If \(f\in X\) and \(h\) is measurable with \(|h|\le|f|\) almost everywhere, then \(h\in X\) and \(\n h_X\le\n f_X\). In the complex case \(\n{a+ib}_X=\n{(a^2+b^2)^{1/2}}_X\) for real \(a,b\) (see \cite[Proposition~2.2.2 and Definition~2.2.3]{MN}). On the Lebesgue interval \(I=[0,1]\), a Köthe--Banach space in the terminology of \cite[\S1.3]{PR} satisfies in addition \(\one\in X\) and \(X\subseteq L_1(I)\) (see also \cite[Definition~1.b.17 and \S1.d]{LT}). We do not need these two additional assumptions in Corollary~\ref{C}(ii).

On any measure space a separable Banach function ideal \(X\) has order-continuous norm. Indeed, if \(0\le f_1\le f_2\le\cdots\le g\) in \(X\), then \(\sup_n f_n\) is measurable and bounded by \(g\) almost everywhere. Hence it belongs to \(X\). The real part of \(X\) is therefore Dedekind \(\sigma\)-complete. Since it is separable, it cannot contain a copy of \(\ell_\infty\). Order continuity follows from \cite[Corollary~2.4.3, (i) and (x)]{MN} (see also \cite[Corollary~4.52]{AB}).

\begin{lemma}[Function representation and duality]\label{rep}
A nonzero Banach lattice \(X\) with order-continuous norm and a weak unit \(u\) of norm one has a lattice isometric representation as an ideal of measurable functions over a probability space \((\Omega,\lambda_0)\), with \(u=\one\). Simple functions are dense. Every continuous linear functional \(\phi\) on \(X\) can be identified with a measurable function, also denoted by \(\phi\), such that
\[
      \phi(x)=\int x\phi\,d\lambda_0,\qquad
      \int |x\phi|\,d\lambda_0<\infty
\]
for every \(x\in X\).
\end{lemma}
For the real case see \cite[Theorem~1.b.14(i)--(iv)]{LT} and \cite[Theorem~1.29(a)--(d)]{PR}. See also \cite[\S5]{JL}. For the given weak unit \(u\) one uses a strictly positive functional \(\phi\) normalized by \(\phi(u)=1\) and takes \(\lambda_0(A)=\phi(P_Au)\) as in the proof on p.~26 of \cite{LT}. Here \(\phi\) need not be a norming functional for \(u\). For complex scalars apply the representation to the real part and extend it complex linearly. The lattice modulus is preserved. Representing the real and imaginary parts of the restriction of a functional to the real part gives the asserted formula.

An operator is \emph{band preserving} if it leaves each band invariant. An order-bounded band-preserving operator is called an \emph{orthomorphism} \cite[Definition~2.41]{AB}. We write
\[
 Z(X)=\{T\in\Op(X): |Tx|\le c|x|\text{ for all }x\in X
                           \text{ and some }c\ge 0\}
\]
for the \emph{ideal center} of \(X\). We shall use the following standard results.

\begin{lemma}[Closed ideals, bands, and multiplication operators]\label{bands}
In the function model of Lemma~\ref{rep}, write \(P_Ax=\one_Ax\) and \(M_bx=bx\).
The norm-closed ideals are precisely the bands \(P_AX\). The operators \(P_A\) are precisely the \emph{band projections}, also called \emph{order projections}. Their commutant is the \emph{ideal center} \(Z(X)\), given by
\[
 \{P_A:A\text{ measurable}\}'=Z(X)
     =\{M_b:b\in L_\infty(\lambda_0)\},\qquad
       \n{M_b}=\n b_\infty .
\]
\end{lemma}
For closed ideals see \cite[Theorem~3.46(3), \S3.3, Exercise~6, and Corollary~4.10]{AB}.
For the concrete description of the band projections and the commutant see
\cite[Propositions~2.1--2.2]{DKL}. The latter proposition is attributed there to Zaanen \cite[Theorem~8]{Za}.

\begin{lemma}[Band projections and the ideal center]\label{refband}
In a Banach lattice with order-continuous norm every norm-closed ideal is a projection band, and band projections commute. In particular this holds in every reflexive Banach lattice, without a separability assumption.

On a nonzero real Banach lattice \(X\) with order-continuous norm, a bounded operator \(T\) commuting with every band projection is \emph{band preserving}, hence an \emph{orthomorphism} and an element of \(Z(X)\). It acts as multiplication by a real bounded measurable function in the function representation of each nonzero principal band. On complexification,
\[
              \sigma(T_{\C})\subset\R,\qquad r(T_{\C})=\n T .
\]
In particular, a quasinilpotent such operator is zero.
\end{lemma}
Indeed, order continuity implies Dedekind completeness, so every band is a projection band \cite[Propositions~1.a.8 and~1.a.10]{LT}. For closed ideals see \cite[Theorem~3.46(3) and Corollary~4.10]{AB}. For the elementary properties of band projections see \cite[Vol.~I, Theorems~24.9(i) and~30.1(i)]{LZ}. For commutation of band projections see \cite[Theorem~1.45(2)]{AB}. In particular, the lattice has the \emph{principal projection property}, i.e., every principal band is a projection band. Thus commutation with all band projections is equivalent to being band preserving \cite[Proposition~3.1.3]{MN}, \cite[Theorem~2.37]{AB}.

The order boundedness in Lemma~\ref{refband} is the theorem of Abramovich, Veksler, and Koldunov \cite[Theorem~4.76]{AB}. For the identification of the orthomorphisms with the ideal center see Wickstead's theorem \cite[Theorem~4.77]{AB}. On \(\{u\}^{dd}\), \(|u|\) is a weak unit, so we can apply Lemma~\ref{bands} on each nonzero principal band. For the spectral assertion see \cite[Theorem~1.8 and the paragraph preceding it]{Sch}.

\begin{lemma}[Idempotents commuting with band projections]\label{idem}
Let \(Y\) be a real or complex Banach lattice with order-continuous norm. If \(Q\in\Op(Y)\) satisfies \(Q^2=Q\) and commutes with every band projection on \(Y\), then \(Q\) is a band projection.
\end{lemma}
\begin{proof}
Since the band projections on the complexification of a real Banach lattice are precisely the complexifications of its band projections \cite[\S2.2]{MN}, we may assume that \(Y\) is complex. Let \(E\) be the real part of \(Y\). Both the real and imaginary parts of \(Q|_E\) commute with every band projection on \(E\). By Lemma~\ref{refband}, they belong to \(Z(E)\), so \(Q\in Z(E)_{\C}=Z(Y)\).

Under the identification of \(Z(Y)\) with \(C(K,\C)\) as a Banach lattice and as a Banach algebra \cite[remark following Lemma~4.6.5]{MN}, \(Q\) corresponds to a function \(q\) satisfying \(q^2=q\). Hence \(q\) takes only the values \(0\) and \(1\). Thus \(0\le Q\le I\), and \(Q\) is a band projection \cite[Lemma~1.2.8(ii) and \S2.2]{MN}.
\end{proof}

\subsection{The numerical range and the Lie algebra of rotations}\label{numsec}

\begin{definition}[Spatial numerical range and skew-Hermitian operators]\label{def-num}
Let \(Y\) be a nonzero real or complex Banach space and let \(B\) be a bounded linear operator on \(Y\). Write
\[
 \Pi(Y)=\{(x,\phi)\in S_Y\times S_{Y^*}:\phi(x)=1\}.
\]
The elements of \(\Pi(Y)\) are \emph{norming pairs}. Following Mart\'in's lecture notes \cite[Definitions~1.1.4 and~1.1.8]{MaNotes}, we define the \emph{spatial numerical range} \(V(B)\) and the \emph{numerical radius} \(v(B)\) of \(B\) by
\[
 V(B)=\{\phi(Bx):(x,\phi)\in\Pi(Y)\},\qquad
 v(B)=\sup_{\lambda\in V(B)}|\lambda|.
\]
The operator \(B\) is called \emph{skew-Hermitian} if \(\operatorname{Re} V(B)=\{0\}\). Over the reals this is equivalent to \(v(B)=0\).
\end{definition}

\begin{lemma}\label{num}
For \(B\in\Op(Y)\) we have
\begin{equation}\label{eq:num}
\begin{aligned}
 B\in\gr(Y)
 &\iff \operatorname{Re} V(B)=\{0\}\\
 &\iff \text{for each }x\in S_Y\text{ there is a }\phi_x\text{ with }
        (x,\phi_x)\in\Pi(Y)\text{ and }\operatorname{Re}\phi_x(Bx)=0.
\end{aligned}
\end{equation}
\end{lemma}
For the first equivalence in \eqref{eq:num} see Rosenthal \cite[Theorem~1.4]{Ro} and Mart\'in \cite[\S2, Proposition~2.1]{Ma}. The second equivalence follows from the bounded-operator theorem of Lumer and Phillips \cite[Theorem~2.1 and Remark~2]{LP}, applied to \(B\) and \(-B\). For the real formulation in terms of numerical positivity see also \cite[\S3, before Proposition~3.1]{KR}.

For a real space \(Y\), \eqref{eq:num} says that \(\gr(Y)=\{B\in\Op(Y):v(B)=0\}\). Thus a positive numerical index \(n(Y)=\inf_{\n B=1}v(B)\) implies \(\gr(Y)=\{0\}\) (see \cite[Definition~1.1.12]{MaNotes}). The converse fails in general \cite[Example~2.8]{KLMM}.

\begin{remark}[Lumer's semi-inner product and the numerical abscissa]\label{lumernum}
For each \(x\in Y\) choose \(Jx\in Y^*\) with \((Jx)(x)=\n x^2\) and \(\n{Jx}=\n x\). This choice need not be unique unless \(Y\) is smooth. Then
\([y,x]=(Jx)(y)\) is a \emph{compatible semi-inner product} in Lumer's convention, linear in its first argument. For every \(B\in\Op(Y)\), the corresponding range \(W_J(B)=\{[Bx,x]:x\in S_Y\}\) has the same closed convex hull as \(V(B)\). The \emph{numerical abscissa} of \(B\) equals its \emph{logarithmic norm},
\[
 \sup\operatorname{Re}V(B)
 =\sup_{x\in S_Y}\operatorname{Re}[Bx,x]
 =\lim_{s\downarrow0}\frac{\n{I+sB}-1}{s}
 =\sup_{t>0}\frac{\log\n{e^{tB}}}{t}.
\]
See \cite[Definition~1, Theorem~2, and Lemma~12]{L1},
\cite[Ch.~1, \S3 and Ch.~3, \S9]{BD}, and \cite[\S2, before Proposition~2.1]{Ma}. For the terminology see \cite[\S14, (14.2)]{TE}.
Over \(\C\), \(B\in\gr(Y)\) exactly when \(H=-iB\) is \emph{Hermitian}, i.e., \(V(H)\subset\R\). Equivalently, \(\n{I+isH}=1+o(|s|)\) as \(s\to0\) in \(\R\) (Vidav's condition, see \cite[\S9]{L1}). See also \cite[Theorem~5.2.6]{FJI}. For Hermitian operators on complex Banach lattices see \cite[Theorems~5.2 and~5.4]{K}. For the underlying real space, \(V(B_{\R})=\operatorname{Re}V(B)\) by \cite[\S15, Corollary~5]{BD2}.
\end{remark}

\begin{lemma}[Band restrictions and off-diagonal terms]\label{off}
The space \(\gr(Y)\) is real linear, norm closed, invariant under conjugation by rotations, and closed under brackets \([B,C]=BC-CB\). If \(P\) is a contractive projection, \(PB|_{PY}\in\gr(PY)\) for \(B\in\gr(Y)\). For \(B\in\gr(Y)\) and disjoint band projections \(P,Q\) on a Banach lattice \(Y\),
\begin{equation}\label{eq:off}
                         PBQ+QBP\in\gr(Y).
\end{equation}
If \(PBQ=0\) for some \(B\in\gr(Y)\), then also \(QBP=0\).
\end{lemma}
\begin{proof}
For the first assertion see \cite[Proposition~1.2.8]{MaNotes}. For this and the assertion concerning contractive projections see \cite[Proposition~9.4.2(i)--(iv)]{FJII}. We recall the short argument. Linearity and norm closedness follow from \eqref{eq:num}. Conjugate the exponentials, then differentiate \(e^{tB}Ce^{-tB}\) at zero to obtain the bracket. If \(x,\phi\) is a norming pair on \(PY\), \(x,\phi P\) is a norming pair on \(Y\), which proves the restriction assertion. It concerns an operator on \(PY\) and makes no assertion about extending its rotations by the identity. For \eqref{eq:off} average the conjugates of \(B\) by
\(\epsilon P+\delta Q+(I-P-Q)\) with weights \(\epsilon\delta\) over the four pairs of signs. Exactly the two cross terms survive. If \(PBQ=0\), then \(A=QBP\in\gr(Y)\) and \(A^2=0\). Thus \(I+tA=e^{tA}\) is an isometry for every real \(t\), which implies \(A=0\).
\end{proof}

For the case of two one-dimensional bands in a real Banach lattice, compare \eqref{eq:off} with Rosenthal \cite[Lemma~3.9 and the proof of Theorem~3.10]{FHS}.

\begin{remark}[The complex off-diagonal operators]\label{KWoff}
For disjoint Hermitian projections \(P,Q\) on a complex Banach space and a Hermitian \(H\), Kalton and Wood \cite[Theorem~2.6]{KW} obtain the two Hermitian operators
\[
                 PHQ+QHP,\qquad i(PHQ-QHP).
\]
The first is the Hermitian counterpart of \eqref{eq:off}. For band projections the second follows from the first by conjugating with the multiplier that equals \(i\) on the range of \(P\) and \(1\) elsewhere. These two operators give the real and imaginary parts of the mixed-term calculation in Lemma~\ref{mixed}. Kalton and Wood cite \cite[\S6, Lemma~4]{BD} in their proof. See also Flinn \cite[Lemmas~2 and~3]{Fl}.
\end{remark}

\subsection{Norming functionals and the associated measures}\label{setup}
Suppose that \(X\) has order-continuous norm and a normalized weak unit \(u\). We use the representation of Lemma~\ref{rep}, with \(u=\one\). For each positive simple function \(f\) bounded away from zero, choose a positive functional \(\phi_f\) such that \(\n{\phi_f}=\n f\) and \(\phi_f(f)=\n f^2\). This is possible since the modulus of a norming functional for \(f\) is again a norming functional for \(f\). Put
\begin{equation}\label{eq:pf}
 p_f=\frac{\phi_f}{f},\qquad d\nu_f=p_f\,d\lambda_0,\qquad \mu=\nu_{\one}.
\end{equation}
Then \(\int x p_f\,d\lambda_0=\phi_f(x/f)\) for every \(x\in X\). Since \(1/f\) is bounded, \(p_f\) defines a continuous functional on \(X\). In particular, \(\nu_f\) is finite, \(\int f^2p_f\,d\lambda_0=\n f^2\), and \(\mu\) is a probability measure. We allow \(p_f\) to vanish on a set of positive measure. For comparison with \cite[\S3.2, (3.3)]{real}, put
\begin{equation}\label{eq:wf}
 w_f=\frac{d\nu_f}{d(\mu+\nu_f)}=\frac{p_f}{p_{\one}+p_f}
     =\frac{\phi_f}{f\phi_{\one}+\phi_f}.
\end{equation}
We take \(w_f=0\) wherever both densities vanish. Thus \(0\le w_f\le1\) and \(\{w_f>1/2\}=\{p_f>p_{\one}\}\) modulo null sets.

\newsec{The commutant of the Lie algebra}{algebra}
Recall that \(Y\) is \emph{convex transitive} if for every \(y\in S_Y\) the closed convex hull of \(\{Ty:T\in\iso(Y)\}\) is the closed unit ball of \(Y\). In particular, every almost transitive space is convex transitive.
\begin{lemma}[Conjugating a commuting band projection]\label{comm}
Let \(Y\) be a real or complex Banach lattice with order-continuous norm. If \(Y\) is real, assume in addition that \(Y\) is convex transitive and \(\gr(Y)\ne\{0\}\). Suppose that a band projection \(P\) commutes with every \(B\in\gr(Y)\).
Then \(T^{-1}PT\) is a band projection for every \(T\in\iso(Y)\).

Moreover, if \(Y\) is transitive and has a weak unit, then \(P=0\) or \(P=I\).
\end{lemma}
\begin{proof}
Fix \(T\in \iso(Y)\) and put \(Q=T^{-1}PT\). For \(B\in\gr(Y)\), Lemma~\ref{off} gives \(TBT^{-1}\in\gr(Y)\). Commuting \(P\) with \(TBT^{-1}\) and conjugating back gives \(QB=BQ\).

\lead{The complex case.}Here no transitivity assumption is needed. Indeed, \(iF\in\gr(Y)\) for every band projection \(F\), since \(e^{itF}=I-F+e^{it}F\) preserves modulus. Hence \(Q\) commutes with \(iF\) and therefore with \(F\). Since \(Q^2=Q\), Lemma~\ref{idem} proves the first assertion in this case.

\lead{The real case.}The rotation \(R=I-2Q=T^{-1}(I-2P)T\) satisfies \(R^2=I\) and commutes with every \(B\in\gr(Y)\).

\lead{Claim.}The rotation \(R\) commutes with every band projection.

Once this is proved, the same will hold for \(Q=(I-R)/2\), and Lemma~\ref{idem} will again apply.

Fix a band projection \(L\), put \(N=I-L\), \(V=I-2L\), and take \(B\in\gr(Y)\). Set
\[
 C=\tfrac12(R-VRV)=LRN+NRL,\qquad A=LBN+NBL.
\]
By Lemma~\ref{off}, \(A\in\gr(Y)\). Also \(V\in\iso(Y)\) and \(V^{-1}=V\), so the same lemma gives \(VB_1V\in\gr(Y)\) whenever \(B_1\in\gr(Y)\). Thus \(R\) commutes with \(VB_1V\). Conjugating by \(V\), we see that \(VRV\) commutes with \(B_1\). Consequently \(C\) commutes with every member of \(\gr(Y)\), and in particular \(CA=AC\).

We first show that \(CA\) commutes with every band projection. Each of \(C\) and \(A\) maps \(LY\) into \(NY\) and \(NY\) into \(LY\). Hence \(CA\) leaves both bands invariant and
\[
                     CA=LCAL+NCAN.
\]
To see what happens on a subband of \(NY\), let \(F\) be a band projection with \(F\le N\). Since \(LF=FL=0\), Lemma~\ref{off} gives
\[
                  A_F=LBF+FBL\in\gr(Y).
\]
We have \(NF=FN=F\), and hence
\[
                 A_F N=LBF=AF,\qquad NA_F=FBL=FA.
\]
Now \(C\) commutes with \(A_F\) as well as with \(A\). Thus
\[
 \begin{aligned}
 (NCAN)F&=NCAF=NCA_F N\\
        &=NA_F CN=FACN=FCAN=F(NCAN).
 \end{aligned}
\]
Interchanging \(L\) and \(N\), we obtain \((LCAL)F=F(LCAL)\) for every band projection \(F\le L\). Finally, an arbitrary band projection \(H\) is the sum of the band projections \(HL\le L\) and \(HN\le N\). Each commutes with the corresponding summand of \(CA\) and annihilates the other summand on both sides. Thus \(HCA=CAH\).

\lead{The spectral argument.}Use the complexification with norm \(\sup_{\theta}\|\operatorname{Re}(e^{i\theta}z)\|\), so real isometries extend to isometries. This complexification norm is equivalent to the lattice norm, as both lie between the maximum and the sum of the norms of the real and imaginary parts. The rotation \(U=RV\) has spectrum on the unit circle by the bounds for its positive and negative powers. Since
\[
                C^2=(2I-U^2-U^{-2})/4 ,
\]
spectral mapping gives \(\sigma(C^2)\subset[0,1]\), hence \(\sigma(C)\subset\R\). Also \(\sigma(A)\subset i\R\) by spectral mapping for \(e^{tA}\). As \(C,A\) commute, \(\sigma(CA)\subset i\R\). For clarity, put them in a maximal commutative unital subalgebra of the complex operator algebra. This is closed and inverse closed, since an inverse commutes with everything commuting with the original element. The spectrum in this algebra is given by character values, which multiply.

By Lemma~\ref{refband}, the spectrum of \(CA\) is also real and the spectral radius equals its norm in the real lattice. Thus \(CA=0\). Multiplying on the left and on the right by \(N=I-L\), we obtain
\begin{equation}\label{eq:comm}
 (I-L)R L B(I-L)=0
                   \qquad(L\text{ any band projection},\ B\in\gr(Y)).
\end{equation}

Let \(M\) be the closed linear span of all \(F B H y\) with \(F,H\) disjoint band projections, \(B\in\gr(Y)\), \(y\in Y\). It is invariant under all band projections, hence is an ideal. Indeed any vector dominated in modulus by \(|z|\), \(z\in M\), is approximable by simple multiples of \(z\) in its principal band. The band projections there extend by zero to the whole lattice. Thus \(M\) is a band by Lemma~\ref{refband}. Put \(D=I-P_M\).

Fix \(B\in\gr(Y)\). For every band projection \(F\), the definition of \(M\) gives
\(DFB(I-F)=D(I-F)BF=0\), and hence
\[
                 FDB=DFB=DFBF=DBF.
\]
Thus \(DB\) belongs to \(Z(Y)\) by Lemma~\ref{refband}. Taking \(F=D\) gives \(DB=DBD\). By Lemma~\ref{off} applied to the contractive projection \(D\), the operator \(B_D=(DB)|_{DY}\) belongs to \(\gr(DY)\). On each principal band of \(DY\), it acts as multiplication by a real function \(b\). If \(b\ge\varepsilon>0\) on a set \(E\) of positive measure in this representation, then \(\n{e^{tB_D}\one_E}\ge e^{t\varepsilon}\n{\one_E}\) for \(t>0\), a contradiction. Applying the same argument to \(-B_D\) gives \(b=0\) almost everywhere. Consequently \(B_D=0\), so \(DB=B_DD=0\).

Here we use both additional hypotheses in the real case. Choose \(B\in\gr(Y)\) and \(y\in Y\) with \(By\ne0\). For each rotation \(T\), \(TBT^{-1}\in\gr(Y)\), so \(TBy=(TBT^{-1})Ty\in\ker D\). The closed subspace \(\ker D\) therefore contains the closed convex hull of the orbit of \(By\). By convex transitivity this is the closed ball of radius \(\n{By}>0\) centered at zero. Thus \(\ker D=M=Y\).

Finally fix any band projection \(L_0\). For \(FH=0\) as above apply \eqref{eq:comm} with \(L=L_0F\). Multiplication on the left by \(I-L_0\) and on the right by \(H\) gives
\[
                      (I-L_0)RL_0(F B H y)=0 .
\]
We have proved that the vectors \(FBHy\) span a dense subspace. Thus \((I-L_0)RL_0=0\). Replacing \(L_0\) by \(I-L_0\) gives \(L_0R(I-L_0)=0\). It follows that \(R\), and hence \(Q=(I-R)/2\), commutes with every band projection. By Lemma~\ref{idem}, \(Q\) is a band projection.

\lead{Proof of the last assertion.}Only here do we use transitivity and the existence of a weak unit in \(Y\). Let \(u\) be a normalized weak unit and suppose \(P\ne0\). By transitivity there is a rotation \(T\) sending \(u\) to a unit vector in \(PY\). The band projection \(T^{-1}PT\) fixes \(u\), so its range contains the band generated by \(u\), which is all of \(Y\). Thus \(P=I\).
\end{proof}

\newsec{Norming functionals and the proofs~of Theorems~\ref*{B} and~\ref*{Br}(i)--(ii)}{ratios}
\markboth{\thesection\quad Norming functionals and transitivity}{}
\begingroup
\setlength{\abovedisplayskip}{5pt plus 1pt minus 2pt}
\setlength{\belowdisplayskip}{5pt plus 1pt minus 2pt}
The comparison of the norming functionals at two positive functions goes back to Lumer \cite[Lemma~5 and Theorem~9]{L2}. Neither transitivity nor smoothness is needed in Lemmas~\ref{mixed}--\ref{quadratic} or Proposition~\ref{recover}. In the proofs of Theorems~\ref{B} and~\ref{Br}(i) we use transitivity only through Lemma~\ref{comm}.

\begin{lemma}[Mixed terms on disjoint supports]\label{mixed}
Let \(X\) be a real or complex Banach lattice with order-continuous norm and a weak unit \(u\) of norm one. Represent \(X\) as a function ideal on a probability space \((\Omega,\lambda_0)\) with \(u=\one\), as in Lemma~\ref{rep}.

Let \(f\) be a positive simple function bounded away from zero. Choose a positive functional \(\phi_f\in X^*\) such that \(\n{\phi_f}=\n f\) and \(\phi_f(f)=\n f^2\), and put \(p_f=\phi_f/f\). Fix \(B\in\gr(X)\). For bounded measurable functions \(h,k\) with disjoint supports, we have
\begin{equation}\label{eq:mixed}
 I_f(h,k):=\int\overline h\,(Bk)p_f\,d\lambda_0=-\overline{I_f(k,h)}.
\end{equation}
In the real case omit all conjugations.
\end{lemma}
\begin{proof}
On a finite partition with projections \(P_j\), set \(a_{jk}=\phi_f(P_j B P_k f)\). For a simple unimodular function \(\eta=\sum_j\eta_j\one_{A_j}\), the functional \(g\mapsto\phi_f(\bar\eta g)\) norms \(\eta f\) with the same normalization. By \eqref{eq:num},
\[
                  \operatorname{Re}\sum_{j,k}\bar\eta_j\eta_k a_{jk}=0.
\]
Over \(\R\), averaging with sign weights as in Lemma~\ref{off} gives \(a_{jk}+a_{kj}=0\) for \(j\ne k\). Over \(\C\), compare the coefficient of the character \(\bar\eta_j\eta_k\) on the torus to obtain \(a_{jk}+\bar a_{kj}=0\). Equivalently apply Remark~\ref{KWoff} to \(-iB\) and the projections \(P_j,P_k\), and evaluate both Hermitian operators at \(f\). This proves \eqref{eq:mixed} for \(h=P_jf,\ k=P_kf\). For bounded \(h,k\) as in the lemma, approximate \(h/f,k/f\) uniformly by simple functions with disjoint supports. Use a common refinement, sum the identities for distinct indices, and pass to the limit. The integrals converge since multiplication by a bounded function is continuous on \(X\) and \(p_f\) defines a continuous functional on \(X\) (see \S\ref{setup}).
\end{proof}

For real function spaces the case in which each \(p_f\) is a scalar multiple of a fixed density goes back to Kalton and Randrianantoanina \cite[proof of Theorem~4.3]{KR} (see also \cite[Proposition~2.8]{Diss} and \cite[Proposition~3]{Ra}). Here we compare \(p_f\) and \(p_g\) on the set where one dominates the other.

\begin{lemma}[Comparing two densities]\label{compare}
Let $X$ be a real or complex Banach lattice with order-continuous norm and a normalized weak unit, represented as in Lemma~\ref{rep}. Let $f$ and $g$ be positive simple functions bounded away from zero, and let $p_f$ and $p_g$ be as in \eqref{eq:pf}. Then, for $E=\{p_f>p_g\}$, the band projection $P_E$ commutes with every $B\in\gr(X)$.
\end{lemma}
\begin{proof}
Fix $B\in\gr(X)$ and put $F=E^c$. Define
\[
      a=p_g/p_f\quad\text{on }E,\qquad b=p_f/p_g\quad\text{on }F,
\]
taking $0/0=0$ on $F$ and extending each function by zero. Thus $0\le a<1$ on $E$ and $0\le b\le1$ on $F$. For bounded $h,k$ supported on $E,F$, respectively, use $p_f=bp_g$ on $F$ and $p_g=ap_f$ on $E$. Two applications of \eqref{eq:mixed} give
\begin{equation}\label{iteration}
 I_f(h,k)=-\overline{I_f(k,h)}
          =-\overline{I_g(bk,h)}
          =I_g(h,bk)=I_f(ah,bk).
\end{equation}

The two factors play different roles. The powers of $b$ stay bounded, while $a^n h$ tends to zero in $X$. The strict inequality defining $E$ suffices even when the essential supremum of $a$ is one.

Iterating \eqref{iteration} and using \eqref{eq:mixed} once more, we obtain
\[
 |I_f(h,k)|=|I_f(b^n k,a^n h)|
 \le \n{k}_\infty\n{p_f}_{X^*}\n{B}\,\n{a^n h}_X\longrightarrow0.
\]
Indeed, $a^n|h|\downarrow0$, so order continuity applies. We need no order continuity of the dual norm. Since $p_f>0$ on $E$ and $h$ is arbitrary there, $Bk=0$ almost everywhere on $E$. Bounded functions supported on $F$ are dense in $P_F X$, so $P_EBP_F=0$. By Lemma~\ref{off}, we also have $P_FBP_E=0$. Since $P_F=I-P_E$, it follows that $P_EB=P_EBP_E=BP_E$. Thus $P_E$ commutes with every $B\in\gr(X)$.
\end{proof}

\begin{lemma}[A quadratic estimate]\label{quadratic}
Let $X$ be a real or complex Banach lattice with order-continuous norm and a normalized weak unit, represented as in Lemma~\ref{rep}. Let $f$ and $g$ be simple functions satisfying $0<m\le f,g\le M$, and let $p_f$ and $p_g$ be as in \eqref{eq:pf}. Suppose that
\begin{equation}\label{split}
  \n x^2=\n{P_A x}^2+\n{(I-P_A)x}^2\qquad(x\in X)
\end{equation}
for $A=\{p_f>p_g\}$ and $A=\{p_g>p_f\}$. Then
\begin{equation}\label{quad}
   \n{p_f-p_g}_{L_1(\lambda_0)}\le \frac{2M^2}{m^4}\n{f-g}_\infty^2 .
\end{equation}
\end{lemma}
\begin{proof}
Put $E=\{p_f>p_g\}$ and $F=E^c$. Since $\n{\phi_f}=\n f$, for every $v\in X$ we have
\[
      2|\phi_f(v)|\le 2\n f\n v\le \n f^2+\n v^2,
\]
with equality at $v=f$. Recall that $f$ and $g$ are real and positive, even when $X$ is complex. Since $\phi_f$ is positive, we can omit the absolute value whenever $v\ge0$.

Take $v=f+tP_E f$ with $-1<t<1$. By \eqref{split}, $\n v^2-\n f^2=(2t+t^2)\n{P_Ef}^2$. Thus
\[2t\phi_f(P_E f)\le(2t+t^2)\n{P_Ef}^2.\]
Letting $t$ tend to zero from both sides and arguing similarly for $g$, we obtain
\[
     \int_E f^2p_f\,d\lambda_0=\n{P_E f}^2,\qquad
     \int_E g^2p_g\,d\lambda_0=\n{P_E g}^2.
\]
Subtracting the first identity from $\int f^2p_f\,d\lambda_0=\n f^2$ and using \eqref{split}, we obtain $\int_F f^2p_f\,d\lambda_0=\n{P_F f}^2$.

Now take $v=P_Eg+P_F f$. Since $P_Ev=P_Eg$ and $P_Fv=P_Ff$, applying \eqref{split} to $v$ gives
\[
 \n v^2=\n{P_Ev}^2+\n{P_Fv}^2=\n{P_Eg}^2+\n{P_Ff}^2.
\]
Recalling that $\phi_f$ has density $fp_f$ and applying \eqref{split} also to $f$, we get
\[
 \begin{aligned}
  2\int_E fg p_f\,d\lambda_0+2\n{P_F f}^2
       &= 2\phi_f(v)\le\n f^2+\n v^2\\
       &= \n{P_E f}^2+\n{P_E g}^2+2\n{P_F f}^2.
 \end{aligned}
\]
Cancelling $2\n{P_F f}^2$ gives
\[
   2\int_E fg p_f\,d\lambda_0\le\int_E f^2p_f\,d\lambda_0+\int_E g^2p_g\,d\lambda_0.
\]
Consequently,
\[
 m^2\int (p_f-p_g)_+\,d\lambda_0
 \le \int_E g^2(p_f-p_g)\,d\lambda_0
 \le \int_E(g-f)^2p_f\,d\lambda_0
 \le \frac{M^2}{m^2}\n{f-g}_\infty^2.
\]
The last inequality follows from $m^2\int p_f\,d\lambda_0\le\n f^2\le M^2$. Interchanging $f$ and $g$ gives the corresponding estimate for $(p_g-p_f)_+$. Adding the two estimates and dividing by $m^2$ proves \eqref{quad}.
\end{proof}

Let \(X\) be a real or complex Banach lattice with order-continuous norm and a weak unit. If \eqref{criterion} below holds for \emph{every} band projection \(P\), it is easy to see that \(X\) is isometric to a Hilbert space.

The following proposition shows that it suffices to assume \eqref{criterion} for the band projections which commute with every \(B\in\gr(X)\).

\begin{proposition}\label{recover}
Let \(X\) be a real or complex Banach lattice with order-continuous norm and a weak unit. Let $\mathcal{C}(\gr(X))$ denote the Boolean algebra of all band projections \(P\) commuting with every \(B\in\gr(X)\).  Suppose that
\begin{equation}\label{criterion}
 \n x^2=\n{Px}^2+\n{(I-P)x}^2\qquad(x\in X,\ P\in\mathcal{C}(\gr(X))).
\end{equation}
Then \(X\) is isometric to a Hilbert space.
\end{proposition}
\begin{proof}
Normalize the weak unit and represent $X$ as in Lemma~\ref{rep}. For each positive simple function $f$ bounded away from zero, choose $\phi_f$ and put $p_f=\phi_f/f$ as in \eqref{eq:pf}.

\lead{Why the densities coincide.}Let $f$ and $g$ be simple functions with $0<m\le f,g\le M$. By Lemma~\ref{compare}, both $P_{\{p_f>p_g\}}$ and $P_{\{p_g>p_f\}}$ commute with every $B\in\gr(X)$. Thus \eqref{criterion} gives \eqref{split} for both sets, and Lemma~\ref{quadratic} applies. For a positive integer $n$, put
\[
 f_j=\left(1-\frac{j}{n}\right)f+\frac{j}{n}g
 \qquad (j=0,\ldots,n).
\]
Since $f_0=f$ and $f_n=g$, we have the telescoping sum
\[
 p_f-p_g=\sum_{j=1}^n\bigl(p_{f_{j-1}}-p_{f_j}\bigr).
\]
At each intermediate $f_j$ we choose the norming functional once, so that the same density occurs twice with opposite signs.

Each $f_j$ is a simple function satisfying $m\le f_j\le M$, so \eqref{quad} applies to every pair $f_{j-1},f_j$ with the \emph{same} constant, independent of $j$ and $n$. By the triangle inequality and \eqref{quad},
\[
 \begin{aligned}
 \n{p_f-p_g}_{L_1(\lambda_0)}
 &\le \sum_{j=1}^n \n{p_{f_{j-1}}-p_{f_j}}_{L_1(\lambda_0)}\\
 &\le \frac{2M^2}{m^4}\sum_{j=1}^n \n{f_{j-1}-f_j}_\infty^2
 =\frac{2M^2}{m^4}\,\frac{\n{f-g}_\infty^2}{n},
 \end{aligned}
\]
since $f_{j-1}-f_j=(f-g)/n$. Letting $n$ tend to infinity gives $p_f=p_g$ almost everywhere.

\lead{The norm on $X$.}Taking $g=\one$ in the preceding argument, we obtain $p_f=p_{\one}$ almost everywhere for every positive simple function $f$ bounded away from zero. Indeed, we may decrease $m$ and increase $M$, if necessary, so that $m\le 1\le M$. Hence
\begin{equation}\label{norm}
 \n f^2=\phi_f(f)=\int f^2p_f\,d\lambda_0=\int f^2p_{\one}\,d\lambda_0.
\end{equation}
In particular, $\int p_{\one}\,d\lambda_0=\n{\one}^2=1$. We have compared the densities directly, without dividing by $p_{\one}$ or assuming that it is strictly positive.

For a nonnegative simple function $s$ apply \eqref{norm} to $s+\varepsilon\one$. As $\varepsilon\downarrow0$, we have $\n{\varepsilon\one}=\varepsilon$ and $(s+\varepsilon\one)^2\to s^2$ uniformly. Since $p_{\one}$ is integrable, $\n s^2=\int s^2 p_{\one}\,d\lambda_0$. Taking $s=|h|$ gives $\n h^2=\n{|h|}^2=\int |h|^2p_{\one}\,d\lambda_0$ for every real or complex simple function $h$.

Finally, let $x\in X$ and choose nonnegative simple functions $s_n\uparrow |x|$ almost everywhere. Since $0\le s_n\le |x|$, we have $s_n\in X$. Moreover, $|x|-s_n\downarrow0$, so order continuity gives $\n{|x|-s_n}\to0$. By the monotone convergence theorem,
\[
 \n x^2=\n{|x|}^2=\lim_{n\to\infty}\n{s_n}^2
 =\lim_{n\to\infty}\int s_n^2p_{\one}\,d\lambda_0
 =\int |x|^2p_{\one}\,d\lambda_0.
\]
Thus the given norm is induced by the inner product
\[
 \langle x,y\rangle=\int x\,\overline y\,p_{\one}\,d\lambda_0 \qquad (x,y\in X).
\]
Since $X$ is complete in this norm, it is a Hilbert space.
\end{proof}

\endgroup
\phantomsection\label{proofgen}\begin{proof}[\textbf{Proof of Theorems~\ref{B} and~\ref{Br}(i)}]
In the complex case \(iI\in\gr(X)\), and in the real case \(\gr(X)\ne\{0\}\) by hypothesis. Since \(X\) is transitive and has a weak unit, Lemma~\ref{comm} implies that every band projection commuting with all \(B\in\gr(X)\) is either \(0\) or \(I\). Thus \eqref{criterion} holds, and Proposition~\ref{recover} gives the conclusion.
\end{proof}

\begin{proof}[\textbf{Proof of Theorem~\ref{Br}(ii)}]
Every nonzero separable Banach lattice has a weak unit. Hence (i) applies in infinite dimensions, and Mazur's theorem \cite{Maz} applies in finite dimensions.
\end{proof}

\newsec{Almost transitivity and the proofs of Corollary~\ref*{D} and Theorem~\ref*{Br}(iii)}{almost}
\markboth{\thesection\quad Almost transitivity}{}

We first show how to obtain \eqref{criterion} without mapping a weak unit into a prescribed band.

\begin{lemma}\label{partitions}
Let \(X\) be an almost transitive real or complex Banach lattice isomorphic to a Hilbert space. Let \(\mathcal P\) be a Boolean algebra of band projections on \(X\) such that \(T^{-1}\mathcal P T=\mathcal P\) for every \(T\in\iso(X)\). Then
\[
                \n x^2=\n{Px}^2+\n{(I-P)x}^2
                    \qquad(x\in X,\ P\in\mathcal P).
\]
\end{lemma}
\begin{proof}
Choose a Hilbert norm \(\n{\cdot}_H\) such that \(\n x\le\n x_H\le K\n x\). Put
\[
                    s_\pi(x)=\left(\sum_{Q\in\pi}\n{Qx}^2\right)^{1/2},
\]
where \(\pi\) is a partition of \(I\), that is, a finite family of pairwise disjoint projections in \(\mathcal P\) with sum \(I\).
For independent random signs \(\varepsilon_Q\), the vector \(\sum_{Q\in\pi}\varepsilon_Q Qx\) has modulus \(|x|\), and hence norm \(\n x\). Thus
\[
  \n x^2\le \Expect\left\lVert \sum_{Q\in\pi}\varepsilon_Q Qx
  \right\rVert_H^2
   =\sum_{Q\in\pi}\n{Qx}_H^2\le K^2\n x^2.
\]
It follows that \(K^{-1}\n x\le s_\pi(x)\le K\n x\). Since each \(s_\pi\) is a norm, the functions \(s_\pi\) are uniformly \(K\)-Lipschitz. Consequently
\[
           s_+(x)=\sup_\pi s_\pi(x),\qquad s_-(x)=\inf_\pi s_\pi(x)
\]
are continuous. We do not need the infimum to be a norm. Both functions are invariant under rotations since \(s_\pi(Tx)=s_{T^{-1}\pi T}(x)\). By almost transitivity and homogeneity there are \(a,b>0\) such that \(s_+(x)=a\n x\) and \(s_-(x)=b\n x\).

Fix \(P\in\mathcal P\). Given any two partitions \(\pi,\tau\), the nonzero projections in
\[
             \{PQ:Q\in\pi\}\ \cup\ \{(I-P)Q:Q\in\tau\}
\]
form a partition of \(I\) in \(\mathcal P\). Hence
\[
 b^2\n x^2\le s_\pi(Px)^2+s_\tau((I-P)x)^2\le a^2\n x^2.
\]
Since \(\pi\) and \(\tau\) can be chosen independently, the supremum of the middle expression is \(s_+(Px)^2+s_+((I-P)x)^2\), and its infimum is \(s_-(Px)^2+s_-((I-P)x)^2\). Substituting \(s_+=a\n{\cdot}\) and \(s_-=b\n{\cdot}\) and cancelling \(a^2\) and \(b^2\), respectively, gives
\[
 \n{Px}^2+\n{(I-P)x}^2\le\n x^2,\qquad
 \n x^2\le\n{Px}^2+\n{(I-P)x}^2. \qedhere
\]
\end{proof}

A Banach lattice isomorphic to a Hilbert space need not have a weak unit. We shall use the following separable reduction. For related results on transitive spaces see \cite{C} and \cite[Theorem~2.24]{BR}, and for microtransitive spaces see \cite[Theorem~2.6]{CD}.

\begin{lemma}\label{sep}
Let \(X\) be a real or complex almost transitive Banach lattice, \(D\subset X\) a separable set, and \(\mathcal T\subset \iso(X)\) countable. Then there exist a separable closed sublattice \(Y\supset D\) and a countable subgroup \(\Gamma\) of \(\iso(X)\) containing \(\mathcal T\) such that \(\gamma Y=Y\) for every \(\gamma\in\Gamma\) and for every $y\in S_Y$, the orbit  \(\Gamma y\)  is dense in \(S_Y\).
\end{lemma}
\begin{proof}
Adjoin a nonzero vector to \(D\) if necessary. The closed sublattice generated by a separable set is separable. Indeed, starting with a countable dense subset, close under rational linear combinations and modulus, and over the complex field also under conjugation and multiplication by \(i\). Take the norm closure.

Let \(Y_0\) be the closed sublattice generated by \(D\) and let \(\Gamma_0\) be the group generated by \(\mathcal T\). Given \(Y_n,\Gamma_n\), choose a countable dense subset \(D_n\) of \(S_{Y_n}\). For \(a,b\in D_n\) and \(k\ge1\) choose \(T_{a,b,k}\in \iso(X)\) with \(\n{T_{a,b,k}a-b}<1/k\). Let \(\Gamma_{n+1}\) be the group generated by \(\Gamma_n\) and these rotations, and \(Y_{n+1}\) the closed sublattice generated by \(\bigcup_{\gamma\in\Gamma_{n+1}}\gamma Y_n\).

Put \(Y=\overline{\bigcup_n Y_n}\) and \(\Gamma=\bigcup_n\Gamma_n\). Each \(\gamma\in\Gamma\) and its inverse map \(\bigcup_n Y_n\) into itself, so \(\gamma Y=Y\). Any two points of \(S_Y\) can be approximated simultaneously by elements of the same \(D_n\). The choice of the rotations and the triangle inequality now give the assertion.
\end{proof}

\begin{proof}[\textbf{Proof of Corollary~\ref{D} and Theorem~\ref{Br}(iii)}]
Suppose first that \(X\) has a weak unit. Since \(X\) is reflexive, its norm is order continuous. In either scalar field \(\gr(X)\ne\{0\}\). Let \(\mathcal C=\mathcal C(\gr(X))\) be the Boolean algebra of Proposition~\ref{recover}. By Lemma~\ref{comm}, \(T^{-1}PT\) is a band projection whenever \(P\in\mathcal C\) and \(T\in\iso(X)\). It commutes with every \(B\in\gr(X)\) since \(P\) commutes with \(TBT^{-1}\). Applying this also to \(T^{-1}\) gives \(T^{-1}\mathcal C T=\mathcal C\). Thus Lemma~\ref{partitions} gives \eqref{criterion}, and Proposition~\ref{recover} applies.

In general, fix \(x,y\in X\). Choose \(0\ne B\in\gr(X)\) and \(z\in X\) with \(Bz\ne0\). Apply Lemma~\ref{sep} to
\[
              D=\{x,y,z\},\qquad \mathcal T=\{e^{qB}:q\in\mathbb Q\}.
\]
Then \(Y\) is almost transitive, isomorphic to a Hilbert space, and has a weak unit. For \(v\in Y\), taking rational \(q\to t\) gives \(e^{tB}v\in Y\) by closedness. Applying this also to \(-t\) gives \(e^{tB}Y=Y\). Differentiating at zero shows that \(BY\subseteq Y\), so \(B|_Y\in\gr(Y)\). The choice of \(z\in Y\) ensures that \(B|_Y\ne0\). The first part of the proof shows that \(Y\) is isometric to a Hilbert space. Thus \(x,y\) satisfy the parallelogram law. Since \(x,y\in X\) were arbitrary, the norm of \(X\) is induced by an inner product.
\end{proof}

\newsec{An invariant Hilbert norm on~complex~\texorpdfstring{\(L_2\)}{L2} and the proof of Theorem~\ref*{invariantthm}}{invsec}
\markboth{\thesection\quad An invariant Hilbert norm on complex \(L_2\)}{}
\begingroup
\newcommand{\dd}{\,d}
\newcommand{\Rea}{\operatorname{Re}}
\setlength{\abovedisplayskip}{5pt plus 1pt minus 2pt}
\setlength{\belowdisplayskip}{5pt plus 1pt minus 2pt}
Let \(H=L_2(\Om,\mu;\C)\) with its usual norm \(\n{\cdot}_2\), and let \(G\) be a uniformly bounded group of invertible complex linear operators on \(H\) containing all unimodular multipliers. Put \(K=\sup_{T\in G}\n T_{2\to2}\) as in Theorem~\ref{invariantthm}. It suffices to prove the theorem when \(\mu\) is a probability measure. Indeed, by \(\sigma\)-finiteness there exists an integrable function \(\rho>0\) almost everywhere with \(\int_\Om\rho\dd\mu=1\). The map
\[
     V:L_2(\Om,\mu;\C)\longrightarrow L_2(\Om,\rho\mu;\C),
                    \qquad Vx=x/\sqrt\rho ,
\]
is unitary and intertwines multiplication by the same function on the two spaces. Thus \(VGV^{-1}\) has the same bound \(K\), and a weight for this group is also a weight for \(G\).

Henceforth in this section \(\mu\) is a probability measure. We write \(P_E=M_{\one_E}\) for every measurable set \(E\) and use the duality pairing
\begin{equation}\label{dualpair}
 \ip{x}{f}=\int_\Om x\overline{f}\dd\mu,\qquad
 \ip{Tx}{f}=\ip{x}{T^*f}.
\end{equation}
In the notation of Lemma~\ref{rep}, the density of the functional in \eqref{dualpair} is \(\overline f\).

Suppose that \(w\) is positive, bounded above, and bounded away from zero. If \(T^*M_wT=M_w\) for every \(T\in G\), then \(TP_ET^{-1}\) is an orthogonal projection for the inner product with weight \(w\), for every \(T\in G\) and every \(E\). We first seek nonnegative bounded densities satisfying the corresponding operator identities, allowing these densities to vanish. The idea of our proof goes back to Faulkner and Huneycutt's description of the kernel of a contractive projection in terms of a semi-inner product \cite[Lemma~1]{FH}, which prompted us to search for an inner product for which all the projections \(TP_ET^{-1}\) are orthogonal.

\subsection{An auxiliary norm and its norming functionals}
Since \(T^{-1}\in G\) for every \(T\in G\), both \(\n T_{2\to2}\) and \(\n{T^{-1}}_{2\to2}\) are at most \(K\). Put
\begin{equation}\label{dual}
 q^*(f)=\sup_{T\in G}\n{T^*f}_2,\qquad
 q(x)=\sup_{q^*(f)\le1}|\ip{x}{f}|.
\end{equation}
The first expression is a norm between \(\n f_2\) and \(K\n f_2\). Its unit ball is closed, convex, and balanced, so by the bipolar theorem \(q^*\) is the dual norm of \(q\). In particular,
\begin{equation}\label{qnorm}
             K^{-1}\n x_2\le q(x)\le\n x_2\qquad(x\in H).
\end{equation}
For \(U\in G\), \(T^*U^*=(UT)^*\), and \(UT\) runs through \(G\) as \(T\) does. Thus \eqref{dual} gives
\begin{equation}\label{qinv}
 q^*(U^*f)=q^*(f),\qquad q(Ux)=q(x)\qquad(U\in G,\ x,f\in H).
\end{equation}
In particular, since \(G\) contains all unimodular multipliers, both \(q\) and \(q^*\) are lattice norms.

Put \(F(f)=q^*(f)^2\) and \(\alpha=K^{-2}\). For every \(T\in G\), the quadratic form \(\n{T^*f}_2^2-\alpha\n f_2^2\) is nonnegative, hence convex. Taking the supremum over \(T\) shows that \(F(f)-\alpha\n f_2^2\) is convex. Consequently, for all \(f,g\in H\) and \(0<t<1\),
\begin{equation}\label{convex}
 F((1-t)g+tf)\le (1-t)F(g)+tF(f)-\alpha t(1-t)\n{f-g}_2^2 .
\end{equation}
Taking \(t=1/2\) in \eqref{convex} and using \(\n{f-g}_2\ge K^{-1}q^*(f-g)\) shows that \(q^*\) is uniformly convex. For every \(x\ne0\), the Hahn--Banach theorem gives a norming functional, represented by a vector \(Jx\in H\), such that
\begin{equation}\label{normJ}
          q^*(Jx)=q(x),\qquad \ip{x}{Jx}=q(x)^2 .
\end{equation}
By strict convexity of \(q^*\), the functional $Jx$ is unique. Put \(J0=0\).
For every \(x\in H\), \(U\in G\), and measurable unimodular function \(\epsilon\), we have
\begin{equation}\label{cov}
                  U^*J(Ux)=Jx,\qquad J(\epsilon x)=\epsilon Jx, \qquad J|x|=|Jx|.
\end{equation}

\lead{A quadratic estimate.} Put \(\Phi_x(f)=F(f)-2\Rea\ip{x}{f}\). By duality and \eqref{normJ}, for all \(x,f\in H\) we have
\[
   \Phi_x(f)\ge (q^*(f)-q(x))^2-q(x)^2\ge -q(x)^2=\Phi_x(Jx).
\]
Since \(f\mapsto\Rea\ip{x}{f}\) is real linear, \eqref{convex} also holds for \(\Phi_x\). Taking \(g=Jx\) and using minimality, we obtain
\[
    \Phi_x(Jx)\le (1-t)\Phi_x(Jx)+t\Phi_x(f)-\alpha t(1-t)\n{f-Jx}_2^2 .
\]
Subtract \(\Phi_x(Jx)\), divide by \(t\), and let \(t\downarrow0\). Thus
\begin{equation}\label{minimum}
          F(f)-2\Rea\ip{x}{f}\ge -q(x)^2+\alpha\n{f-Jx}_2^2
          \qquad(x,f\in H).
\end{equation}
Taking \(f=Jy\) in \eqref{minimum}, interchanging \(x\) and \(y\), and adding the two inequalities gives
\begin{equation}\label{contJ}
       K^{-2}\n{Jx-Jy}_2^2\le\Rea\ip{x-y}{Jx-Jy}
                               \le\n{x-y}_2\n{Jx-Jy}_2 .
\end{equation}
In particular, \(\n{Jx-Jy}_2\le K^2\n{x-y}_2\).

\lead{The weights.} We first deduce a pointwise estimate from \eqref{contJ}. For a measurable set \(E\) take \(y=(1-2\one_E)x\). By \eqref{cov}, \(Jy=(1-2\one_E)Jx\), so
\[
          2\n{\one_EJx}_2=\n{Jx-Jy}_2
          \le K^2\n{x-y}_2=2K^2\n{\one_E x}_2 .
\]
Squaring and varying \(E\) gives \(|Jx|\le K^2|x|\) almost everywhere. For each \(v\in H\) with full support put
\begin{equation}\label{defmv}
                         m_v=\frac{Jv}{v}.
\end{equation}
Writing \(v=\epsilon|v|\) with \(|\epsilon|=1\), we obtain from \eqref{cov} and the preceding estimate
\begin{equation}\label{boundmv}
               m_v=m_{|v|},\qquad 0\le m_v\le K^2\quad\text{almost everywhere}.
\end{equation}

We shall use the following continuity property. If \(v_j\to v\) in \(H\) and all the functions \(v_j,v\) have full support, then
\begin{equation}\label{strongm}
                   M_{m_{v_j}}\longrightarrow M_{m_v}\quad\text{strongly on }H.
\end{equation}
Indeed, by \eqref{contJ} and \eqref{boundmv},
\[
 \n{(m_{v_j}-m_v)v}_2
 \le K^2\n{v-v_j}_2+\n{Jv_j-Jv}_2\longrightarrow0 .
\]
Multiplying by a bounded function \(b\) gives convergence on every vector \(bv\). These vectors are dense in \(H\), since for \(x\in H\) one can truncate \(x/v\) and multiply back by \(v\). The uniform bound in \eqref{boundmv} now gives \eqref{strongm}.

\subsection{Conjugates of band projections}
\begin{lemma}\label{conjugates}
Let \(\mu\) be a probability measure, and let \(G\) be as in Theorem~\ref{invariantthm}. Suppose that \(v\in H\) has full support, and let \(m_v\) be given by \eqref{defmv}. Then
\begin{equation}\label{inter}
 M_{m_v}R=R^*M_{m_v}\qquad
 (R=TP_ET^{-1},\ T\in G,\ E\text{ measurable}).
\end{equation}
\end{lemma}
\begin{proof}
We first prove the assertion for a positive simple function \(v\) bounded away from zero.
Fix \(T\in G\) and a measurable set \(E_0\). Put \(R=TP_{E_0}T^{-1}\) and \(M=M_{m_v}\). Since \(e^{itP_{E_0}}\) is a unimodular multiplier, \(e^{itR}=Te^{itP_{E_0}}T^{-1}\in G\) for every \(t\in\R\). Thus \(B=iR\) belongs to the Lie algebra of \((H,q)\) by \eqref{qinv}.

We apply Lemma~\ref{mixed} with \(f=v\) and \(B=iR\). To normalize the weak unit \(\one\), use the norm \(q/q(\one)\) and the norming functional represented by \(Jv/q(\one)^2\). The norm is order continuous by \eqref{qnorm}, and \(Jv\ge0\) by \eqref{cov}. Cancelling the common factor \(i/q(\one)^2\) in \eqref{eq:mixed} gives, for bounded \(h,k\) with disjoint supports,
\begin{equation}\label{mixedR}
              \ip{MRk}{h}=\overline{\ip{MRh}{k}}=\ip{R^*Mk}{h}.
\end{equation}

Put \(A=MR-R^*M\). By \eqref{mixedR} and density, \(P_{E^c}AP_E=P_EAP_{E^c}=0\) for every measurable set \(E\). Since \(P_{E^c}=I-P_E\), \(A\) commutes with every \(P_E\). Thus, by Lemma~\ref{bands}, \(A\) is a multiplier. Moreover, \(A^*=-A\), so \(iA=M_b\) for some real function \(b\in L_\infty\).

We show that \(b=0\) almost everywhere. Suppose otherwise. Then there exist a measurable set \(E\) of positive measure, a number \(c>0\), and a sign \(\sigma\in\{-1,1\}\) such that \(\sigma b\ge c\) on \(E\). Equip \(P_EH\) with the restriction of \(q\). Since \(P_E\) is contractive for \(q\), by Lemma~\ref{off} we have
\begin{equation}\label{bandorbit}
       C=\sigma iP_ER|_{P_EH}\in\gr(P_EH),\qquad
       q(e^{tC}x)=q(x)\qquad(t\in\R,\ x\in P_EH).
\end{equation}
Fix \(0\ne x\in P_EH\) and put \(x_t=e^{tC}x\). Since \(Mx_t\) is supported on \(E\), we obtain from \eqref{bandorbit} and \eqref{qnorm}
\begin{equation}\label{growthw}
\begin{aligned}
 \frac{d}{dt}\ip{Mx_t}{x_t}
   &=2\Rea\ip{Cx_t}{Mx_t}
     =\sigma\ip{i(MR-R^*M)x_t}{x_t}\\
   &=\int_E\sigma b|x_t|^2\dd\mu
     \ge c\n{x_t}_2^2\ge c q(x)^2.
\end{aligned}
\end{equation}
By \eqref{boundmv}, \eqref{qnorm}, and \eqref{bandorbit},
\[
      0\le\ip{Mx_t}{x_t}\le K^2\n{x_t}_2^2\le K^4 q(x)^2\qquad(t\in\R).
\]
Integrating \eqref{growthw} from \(0\) to \(t>0\) gives \(ct\,q(x)^2\le K^4 q(x)^2\). Since \(q(x)>0\), this is impossible for \(t>K^4/c\). Thus \(A=0\).

Finally, if \(v\in H\) has full support, approximate \(|v|\) in \(H\) by positive simple functions \(v_j\) bounded away from zero. By \eqref{boundmv} and \eqref{strongm}, \(M_{m_{v_j}}\to M_{m_v}\) strongly. Passing to the limit proves \eqref{inter}.
\end{proof}

\subsection{The supremum of a family of weights}
We use the order given by quadratic forms on bounded self-adjoint operators on \(H\). Put
\begin{equation}\label{defD}
 \DD=\{D\ge0:T^*DT\text{ is a multiplier for every }T\in G\}.
\end{equation}
Taking \(T=I\), we see that each \(D\in\DD\) is itself a multiplier \(M_a\), with \(a\ge0\) almost everywhere. Indeed, testing on characteristic functions gives \(\int_E a\dd\mu\ge0\) for all \(E\). The same test shows that \(M_a\le M_b\) if and only if \(a\le b\) almost everywhere.

For $P=P_E$ and \(R=TPT^{-1}\) we have \(RT=TP\) and \(T^*R^*=PT^*\). Consequently
\[
           T^*(DR-R^*D)T=(T^*DT)P-P(T^*DT).
\]
Since \(T\) is invertible, Lemma~\ref{bands} gives, for \(D\ge0\),
\begin{equation}\label{weightcriterion}
 D\in\DD\quad\Longleftrightarrow\quad DR=R^*D
     \quad\text{for all }R=TP_ET^{-1},\ T\in G,\ E\text{ measurable}.
\end{equation}
In particular, by \eqref{inter}, \(M_{m_v}\in\DD\) for every \(v\in H\) of full support.

\begin{lemma}[Finite maxima]\label{finitemax}
Let \(M_a,M_b\in\DD\). Then \(M_{|a-b|}\) and \(M_{\max(a,b)}\) belong to \(\DD\).
\end{lemma}
\begin{proof}
Put \(c=a+b\) and \(d=(a-b)/c\) on \(\{c>0\}\), with \(d=0\) elsewhere. Then \(|d|\le1\), \(cd=a-b\), and \(c|d|=|a-b|\) almost everywhere.

Fix \(R\) as in \eqref{weightcriterion} and put \(S=M_cR=R^*M_c\). By subtraction in \eqref{weightcriterion},
\[
             M_dS=M_{a-b}R=R^*M_{a-b}=SM_d.
\]
Hence \(S\) also commutes with \(M_{|d|}\), by uniform polynomial approximation of \(t\mapsto|t|\) on \([-1,1]\). Consequently,
\[
       M_{|a-b|}R=M_{|d|}S=SM_{|d|}=R^*M_{|a-b|}.
\]
By \eqref{weightcriterion}, \(M_{|a-b|}\in\DD\). It follows that
\[
       M_{\max(a,b)}=\tfrac12\big(M_a+M_b+M_{|a-b|}\big)\in\DD.\qedhere
\]
\end{proof}

\begin{lemma}[Bounded essential suprema]\label{esup}
Let \(\{M_b:b\in\mathcal B\}\) be a nonempty family in \(\DD\) bounded above by \(CI\). Then \(M_a\), where \(a=\esssup_{b\in\mathcal B} b\), belongs to \(\DD\) and is the least upper bound of the family in \(\DD\).
\end{lemma}
\begin{proof}
Let \(\beta\) be the supremum of the integrals of all finite maxima of members of \(\mathcal B\). Choose finite maxima \(b_n\) with integrals tending to \(\beta\), and set \(a_n=\max(b_1,\ldots,b_n)\). Then \(a_n\uparrow a\le C\) almost everywhere and \(\int a\dd\mu=\beta\). For any \(b\in\mathcal B\), \(\int\max(a_n,b)\dd\mu\le\beta\), so \(\int\max(a,b)\dd\mu\le\int a\dd\mu\). Hence \(b\le a\) almost everywhere. Every upper bound dominates the countably many \(a_n\), hence also \(a\). Thus \(a\) is the essential supremum.

By Lemma~\ref{finitemax}, each \(M_{a_n}\) belongs to \(\DD\). By dominated convergence, \(\n{(M_{a_n}-M_a)x}_2\to0\) for every \(x\in H\). Passing to the limit in \(M_{a_n}R=R^*M_{a_n}\) shows that \(M_a\in\DD\). It is the least upper bound in \(\DD\).
\end{proof}

\subsection{Proof of Theorem~\ref{invariantthm}}
We shall show that the essential supremum of the functions \(m_v\), as \(v\) ranges over all functions in \(H\) of full support, gives a weight \(w\) satisfying \eqref{eq:unitaryweight}. Put
\begin{equation}\label{leastw}
          w=\esssup_v m_v,\qquad M_w=\sup_{\DD}\{M_{m_v}:v\text{ has full support}\}.
\end{equation}
The second equality follows from Lemma~\ref{esup}, since, by \eqref{boundmv}, \(m_v\le K^2\) a.e. To obtain the lower bound, take \(v>0\) a.e. in \(H\). By \eqref{defmv}, \eqref{normJ}, and \eqref{qnorm},
\begin{equation}\label{lowerw}
       \int_\Om wv^2\dd\mu\ge \int_\Om m_vv^2\dd\mu
                  =q(v)^2\ge K^{-2}\n v_2^2 .
\end{equation}
Taking \(v=\one_E+1/n\) in \eqref{lowerw} and letting \(n\to\infty\) gives \(\int_E w\dd\mu\ge K^{-2}\mu(E)\) for every measurable \(E\). Thus
\begin{equation}\label{better}
                     K^{-2}\le w\le K^2\quad\text{a.e}.
\end{equation}

\lead{The action of the group on the weights.}
For \(U\in G\) put
\begin{equation}\label{defGamma}
                \Gamma_U(D)=U^*DU\qquad(D\in\DD).
\end{equation}
By \eqref{defGamma}, for every \(D\in\DD\), we have
\begin{equation}\label{positiveGamma}
          \ip{\Gamma_U(D)x}{x}=\ip{D Ux}{Ux}\ge0\qquad(x\in H).
\end{equation}
Thus \(\Gamma_U(D)\ge0\). Further, for every \(T\in G\), \(T^*\Gamma_U(D)T=(UT)^*D(UT)\) is a multiplier. Hence by \eqref{defD}, \(\Gamma_U\) maps \(\DD\) into itself. Applying the same calculation to \(D_2-D_1\ge0\) shows that \(\Gamma_U\) preserves order. Its inverse \(\Gamma_{U^{-1}}\) also preserves order.

Fix \(T\in G\) and a function \(v\in H\) of full support. We claim that
\begin{equation}\label{dominate}
                         T^*M_{m_v}T\le M_w .
\end{equation}
First suppose that \(x=T^{-1}v\) also has full support. By \eqref{cov},
\[
               (T^*M_{m_v}T)x=T^*Jv=Jx=M_{m_x}x.
\]
By \eqref{defD}, the operator on the left is a multiplier. Two multipliers agreeing on a function of full support are equal. Consequently
\begin{equation}\label{fullcase}
                T^*M_{m_v}T=M_{m_{T^{-1}v}}\le M_w .
\end{equation}

If \(T^{-1}v\) vanishes on a set of positive measure, put
\[
              u_t=v+tT\one,\qquad T^{-1}u_t=T^{-1}v+t\one\qquad(t>0).
\]
For distinct parameters the zero sets of \(u_t\) are pairwise disjoint modulo null sets, since a common zero would be a zero of \(v\). The same conclusion holds for \(T^{-1}u_t\), since the coefficient of \(t\) is \(\one\). A finite measure space admits only countably many pairwise disjoint sets of positive measure. Thus we may choose \(t_j\downarrow0\) such that both \(u_{t_j}\) and \(T^{-1}u_{t_j}\) have full support. Applying \eqref{fullcase} to \(u_{t_j}\) and using \eqref{strongm} gives \eqref{dominate}.

\lead{Invariance.} Since \(\Gamma_T\) and its inverse preserve order on \(\DD\), \(\Gamma_T\) carries the least upper bound of a family to the least upper bound of its image. It follows from \eqref{leastw} and \eqref{dominate} that
\[
           T^*M_wT=\sup_{\DD}\{T^*M_{m_v}T:v\text{ has full support}\}\le M_w .
\]
Applying this inequality to \(T^{-1}\) and multiplying on the left by \(T^*\) and on the right by \(T\) gives the reverse inequality. Therefore
\begin{equation}\label{fixedw}
                       T^*M_wT=M_w\qquad(T\in G).
\end{equation}
By \eqref{better} and \eqref{fixedw}, \(h(x)=\big(\int_\Om w|x|^2\dd\mu\big)^{1/2}\) is an equivalent Hilbert norm invariant under \(G\). This ends the proof of Theorem~\ref{invariantthm}.\hfill\(\square\)

\begin{remark}\label{similar}
The strictly positive multiplication operator \(S=M_{\sqrt w}\) conjugates \(G\) to a subgroup of the unitary group \(\mathscr U\) of \(H\). Indeed, \eqref{better} gives \(\n S_{2\to2}\n{S^{-1}}_{2\to2}\le K^2\), and by \eqref{fixedw},
\[
       (STS^{-1})^*(STS^{-1})=S^{-1}T^*M_wTS^{-1}=I\qquad(T\in G).
\]
Since each \(STS^{-1}\) is invertible, \(SGS^{-1}\subseteq\mathscr U\).
\end{remark}
\endgroup

\newsec{Invariant Hilbert norms on complex Banach lattices}{abstractsec}
\begingroup
\newcommand{\dd}{\,d}
\setlength{\abovedisplayskip}{5pt plus 1pt minus 2pt}
\setlength{\belowdisplayskip}{5pt plus 1pt minus 2pt}
\setlength{\parskip}{1.5pt plus 1pt minus 1pt}
Let \((X,p)\) be a complex Banach lattice linearly isomorphic to a Hilbert space. We first choose an inner product whose norm is equivalent to \(p\) and for which disjoint vectors are orthogonal. We then use Theorem~\ref{invariantthm} to obtain an inner product invariant under all rotations of \((X,p)\).

Recall that \(x\perp y\) means that \(|x|\wedge|y|=0\). In a function lattice this says that \(x\) and \(y\) have disjoint supports up to a null set.

\begin{lemma}[An auxiliary Hilbert norm]\label{auxhilbert}
Let \((X,p)\) be a complex Banach lattice linearly isomorphic to a Hilbert space. Then there exist an inner product \(\ip{\cdot}{\cdot}_0\) on \(X\), with associated norm \(|\cdot|_0\), and a constant \(K\ge1\) such that
\begin{equation}\label{auxnorm}
   |x|_0\le p(x)\le K|x|_0\quad(x\in X),\qquad \text{and}\qquad
   \ip{x}{y}_0=0\quad\text{whenever }x\perp y.
\end{equation}
\end{lemma}
\begin{proof}
Since \(X\) is linearly isomorphic to a Hilbert space, we can choose an inner product \(\ip{\cdot}{\cdot}\) on \(X\) and scale it so that its norm \(\n{\cdot}_2\) satisfies
\[
                  \n x_2\le p(x)\le K\n x_2\qquad(x\in X)
\]
for some \(K\ge1\). Disjoint vectors need not be orthogonal for this inner product. We shall obtain an inner product for which disjoint vectors are orthogonal by averaging over changes of sign on bands.

Since \(X\) is reflexive, every band is a projection band, and the band projections commute (Lemma~\ref{refband}). Each \(I-2P\), with \(P\) a band projection, preserves the modulus of every vector and hence preserves \(p\). Let \(F\) be a finite set of such operators. They are commuting involutions, so the group \(G_F\) they generate is finite. Put
\[
 b_F(x,y)=\frac{1}{|G_F|}\sum_{S\in G_F}\ip{Sx}{Sy}.
\]
This inner product is invariant under every member of \(F\). Since \(p(Sx)=p(x)\), we have
\begin{equation}\label{signbounds}
 K^{-2}p(x)^2\le b_F(x,x)\le p(x)^2,\qquad
 |b_F(x,y)|\le p(x)p(y).
\end{equation}

Order the finite sets \(F\) by inclusion. By compactness of the product of the closed disks of radii \(p(x)p(y)\), indexed by \(x,y\in X\), the net \((b_F)\) has a pointwise cluster point \(b_0\). Sesquilinearity, Hermitian symmetry, and \eqref{signbounds} pass to the limit. Put \(\ip{x}{y}_0=b_0(x,y)\) and \(|x|_0=b_0(x,x)^{1/2}\). Then \(|x|_0\le p(x)\le K|x|_0\). For each fixed band projection \(P\), all sufficiently late averages are invariant under \(I-2P\), and so is \(b_0\).

If \(x\perp y\), let \(P\) be the projection onto the band generated by \(x\). Then \((I-2P)x=-x\) and \((I-2P)y=y\). It follows that \(b_0(x,y)=b_0(-x,y)=0\), as required.
\end{proof}

\begin{theorem}\label{allcomplex}
Let \((X,p)\) be a complex Banach lattice linearly isomorphic to a Hilbert space. Then there exists an equivalent Hilbert norm \(h\) on \(X\) invariant under all rotations of \((X,p)\), that is,
\begin{equation}\label{unitaryinclusion}
                      \iso(X,p)\subseteq\mathscr U(X,h),
\end{equation}
where \(\mathscr U(X,h)\) is the unitary group of \((X,h)\). Given any \(|\cdot|_0\) and \(K\) satisfying \eqref{auxnorm}, we can choose \(h\) so that
\begin{equation}\label{quantitative}
                  K^{-1}|x|_0\le h(x)\le K|x|_0\qquad(x\in X).
\end{equation}
\end{theorem}
\begin{proof}
Fix \(|\cdot|_0\) and \(K\) as in Lemma~\ref{auxhilbert}.

\lead{Case 1. The lattice \(X\) has a weak unit.}Normalize the weak unit in the norm \(p\). Since \(X\) is reflexive, its norm is order continuous. By Lemma~\ref{rep} we may represent \(X\) as a function ideal on a probability space \((\Om,\Sigma,\lambda)\), with this weak unit represented by \(\one\). For \(E\in\Sigma\) put \(\nu(E)=|\one_E|_0^2\).

By \eqref{auxnorm}, \(\nu\) is finitely additive. If \(E\) is the union of pairwise disjoint sets \(E_j\), order continuity gives \(\sum_{j=1}^n\one_{E_j}\to\one_E\) in \(p\), and hence in \(|\cdot|_0\). This proves countable additivity. Further, \(\nu\) and \(\lambda\) are mutually absolutely continuous, since \(\nu(E)=0\) precisely when \(\one_E\) is the zero vector of \(X\).

For any simple function \(f=\sum_j c_j\one_{E_j}\) with pairwise disjoint \(E_j\), orthogonality gives
\[
                  |f|_0^2=\sum_j |c_j|^2\nu(E_j)=\int_\Om |f|^2\dd\nu .
\]
By density and continuity of the modulus, the identity on simple functions extends to a surjective lattice isometry of \((X,|\cdot|_0)\) onto \(L_2(\Om,\nu;\C)\). Since \(p\) is a lattice norm, \(\iso(X,p)\) contains all unimodular multipliers. For \(T\in\iso(X,p)\) we have
\[
                    |Tx|_0\le p(Tx)=p(x)\le K|x|_0 .
\]
Applying Theorem~\ref{invariantthm} with the finite measure \(\nu\) gives \eqref{unitaryinclusion} and \eqref{quantitative}.

\lead{Case 2. The lattice \(X\) has no weak unit.}We seek a self-adjoint operator \(A\) on \((X,|\cdot|_0)\) with
\begin{equation}\label{allforms}
 \begin{split}
             K^{-2} I&\le A\le K^2 I,\\
             \ip{ATx}{Ty}_0&=\ip{Ax}{y}_0
                  \qquad(T\in\iso(X,p),\ x,y\in X).
 \end{split}
\end{equation}
First impose the invariance condition for finitely many triples \((T_j,x_j,y_j)\), \(1\le j\le m\). Let \(Z_0\) be the closed sublattice generated by the \(x_j\), the \(y_j\), and one nonzero vector of \(X\). Inductively, let \(Z_{n+1}\) be the closed sublattice generated by
\[
                Z_n\ \cup\ \bigcup_{j=1}^m\big(T_jZ_n\cup T_j^{-1}Z_n\big).
\]
Each \(Z_n\) is separable. Indeed, a countable dense set of generators gives a countable dense set by iterating rational complex linear combinations, conjugation, and modulus. Thus \(Z=\overline{\bigcup_{n\ge0} Z_n}\) is a separable closed sublattice of \(X\). Both \(T_j\) and \(T_j^{-1}\) map \(Z_n\) into \(Z_{n+1}\), so \(T_j Z=Z\) for every \(j\).

Since \(Z\) is separable, it has a weak unit. The norms restricted to \(Z\) satisfy \eqref{auxnorm} with the same \(K\). Case~1 gives an inner product on \(Z\) invariant under all its rotations, in particular under each \(T_j|_Z\). Take its orthogonal direct sum with \(\ip{\cdot}{\cdot}_0\) on \(Z^{\perp_0}\). By \eqref{quantitative} the operator representing this form satisfies the bounds in \eqref{allforms}. The prescribed identities hold since \(x_j,y_j,T_jx_j,T_jy_j\) all belong to \(Z\).

The order interval \([K^{-2}I,K^2 I]\) is compact in the weak operator topology. Indeed, the forms \((x,y)\mapsto\ip{Ax}{y}_0\) lie in the product of the closed disks of radii \(K^2|x|_0|y|_0\). Sesquilinearity, Hermitian symmetry, and the bounds on the diagonal are closed conditions, and each such form is represented by a bounded operator. Each triple in \eqref{allforms} imposes one further closed condition. By the finite intersection property there exists a single \(A_0\) satisfying all of them. Thus \(h(x)=\ip{A_0x}{x}_0^{1/2}\) has the asserted properties.
\end{proof}

If \(p\) is maximal, then \eqref{unitaryinclusion} is an equality. Thus \(p\) is constant on the \(h\)-unit sphere, so \(p\) is a positive multiple of \(h\). The same conclusion follows under almost transitivity, since \(h\) is then constant on the \(p\)-unit sphere. This gives a second proof of Corollary~\ref{D}.

\subsection{Arbitrary measure spaces}
The conclusion of Theorem~\ref{invariantthm} concerning an invariant inner product holds on any measure space. Representing this inner product by a measurable weight is a separate question.

\begin{corollary}\label{anymeasure}
Let \((\Om,\Sigma,\mu)\) be an arbitrary measure space and let \(H=L_2(\Om,\mu;\C)\ne\{0\}\) with its standard norm. Suppose that \(G\) is a uniformly bounded group of invertible complex linear operators on \(H\) containing all unimodular multipliers, and put \(K=\sup_{T\in G}\n T_{2\to2}\). Then there exists a positive self-adjoint operator \(A\) on \(H\) commuting with every band projection and satisfying
\begin{equation}\label{opgeneral}
              K^{-2}I\le A\le K^2I,\qquad T^*AT=A\quad(T\in G).
\end{equation}
Thus \((x,y)\mapsto\ip{Ax}{y}\) is a \(G\)-invariant inner product on \(H\). If \((\Om,\Sigma,\mu)\) is a direct sum of finite measure spaces with the direct sum \(\sigma\)-algebra and measure, then \(A=M_w\) for a measurable function \(w\) satisfying \eqref{eq:unitaryweight}.
\end{corollary}
\begin{proof}
Put \(p(x)=\sup_{T\in G}\n{Tx}_2\). Then \(p\) is \(G\)-invariant and \(\n x_2\le p(x)\le K\n x_2\). To see that \(p\) is a lattice norm, suppose that \(|x|\le |y|\). Write \(x=ay\) with \(a\) measurable and \(|a|\le1\). Writing \(a=\epsilon\cos\theta\), with \(|\epsilon|=1\) and \(\theta=\arccos|a|\), we see that \(x\) is the average of \(\epsilon e^{i\theta}y\) and \(\epsilon e^{-i\theta}y\). Hence \(p(x)\le p(y)\).

Apply Theorem~\ref{allcomplex} to \((H,p)\) with \(|\cdot|_0=\n{\cdot}_2\), since disjoint functions are orthogonal in the usual inner product. Write the resulting inner product as \(\ip{Ax}{y}\). The bounds in \eqref{quantitative} and the inclusion \(G\subseteq\iso(H,p)\) give \eqref{opgeneral}.

For any band projection \(P\), the operator \(U=I-2P\) belongs to \(\iso(H,p)\), so \(U^*AU=A\) by \eqref{unitaryinclusion}. Also \(U\) is unitary for the usual inner product, since \(PH\) and \((I-P)H\) are orthogonal. Thus \(AU=UA\), hence \(AP=PA\).

In the direct sum case \(A\) preserves each summand. On each nonzero summand it commutes with all band projections, so by Lemma~\ref{bands} it is multiplication by a measurable function. By \eqref{opgeneral} we can choose these functions with values in \([K^{-2},K^2]\), taking the value one on null summands. They define a measurable function \(w\) on \(\Om\) by the definition of the direct sum \(\sigma\)-algebra. Then \(A=M_w\) by density of the finite sums.
\end{proof}

\begin{example}[An invariant Hilbert norm with no measurable weight]\label{nonglobal}
Let \(I\) be uncountable and \(\Om=I\times\{0,1\}\). Let \(\Sigma\) consist of the countable subsets of \(\Om\) and their complements, and let \(\mu\) be counting measure on \(\Sigma\). Then \(H=L_2(\Om,\Sigma,\mu;\C)=\ell_2(\Om;\C)\), since every square summable function has countable support and is therefore measurable.

Define \(a(i,0)=4\) and \(a(i,1)=1\) for \(i\in I\). The function \(a\) is not measurable, since neither \(I\times\{0\}\) nor its complement is countable. Nevertheless, \(Ax=ax\) defines a bounded operator on \(H\), since \(ax\) has countable support for every \(x\in H\). Thus
\[
         p(x)^2=\ip{Ax}{x}
          =\sum_{i\in I}\big(4|x(i,0)|^2+|x(i,1)|^2\big)
\]
defines a Hilbert lattice norm with \(\n x_2\le p(x)\le 2\n x_2\).

Take \(G=\iso(H,p)\). It contains all unimodular multipliers and acts transitively on the \(p\)-unit sphere. Thus \(p\) is maximal and every \(G\)-invariant norm is a positive multiple of \(p\). We have \(K\le2\). For the coordinate vectors, \(p(e_{i,0})=p(2e_{i,1})\), so some rotation takes \(e_{i,0}\) to \(2e_{i,1}\). Hence \(K=2\). The operator \(A\) satisfies \eqref{opgeneral} and commutes with every band projection, since the bands are the coordinate subspaces.

If a measurable weight \(w\) gave a \(G\)-invariant norm, then \(\int_\Om |x|^2w\dd\mu=c\,p(x)^2\) for some \(c>0\) and every \(x\in H\). Testing on the indicator of each singleton gives \(w(i,0)=4c\) and \(w(i,1)=c\) for every \(i\in I\). This contradicts the measurability of \(w\), since \(\{w=4c\}=I\times\{0\}\). Enlarging \(\Sigma\) to the power set of \(\Om\) leaves \(H\) and \(G\) unchanged and makes \(a\) measurable.
\end{example}
\endgroup

\Needspace{5\baselineskip}
\phantomsection\label{refs}\pdfbookmark[1]{References}{references}
\begingroup\fontsize{10pt}{11pt}\selectfont
\endgroup

\bigskip
\begin{flushleft}
\small
\textsc{Department of Mathematics, Miami University, Oxford, OH 45056, USA}\\[2pt]
\textit{Email address}\quad\href{mailto:randrib@miamioh.edu}{\texttt{randrib@miamioh.edu}}
\end{flushleft}

\begin{thebibliography}{99}
\markboth{References}{}
\setlength{\itemsep}{3.5pt plus 1pt minus .75pt}\setlength{\parsep}{0pt}\setlength{\parskip}{0pt}
\interlinepenalty=10000

\bibitem{AB} C.~D. Aliprantis and O. Burkinshaw, \doi{10.1007/978-1-4020-5008-4}{\emph{Positive Operators}}, Springer, Dordrecht, 2006.

\bibitem{Am} D. Amir, \href{https://doi.org/10.1007/978-3-0348-5487-0}{\emph{Characterizations of Inner Product Spaces}}, Operator Theory: Advances and Applications \textbf{20}, Birkhäuser, Basel, 1986.

\bibitem{B} S. Banach, \emph{Théorie des opérations linéaires}, Monografje Matematyczne, t.~I, Warszawa, 1932. Reprinted in \emph{\OE uvres}, vol.~II, PWN, Warszawa, 1979.

\bibitem{BR} J. Becerra Guerrero and A. Rodr\'iguez-Palacios, \href{https://matematicas.unex.es/\string~extracta/Vol-17-1/17j1bece.pdf}{\emph{Transitivity of the norm on Banach spaces}}, Extracta Math. \textbf{17} (2002), 1--58.

\bibitem{BD} F.~F. Bonsall and J. Duncan, \doi{10.1017/CBO9781107359895}{\emph{Numerical Ranges of Operators on Normed Spaces and of Elements of Normed Algebras}}, London Math. Soc. Lecture Note Ser. \textbf{2}, Cambridge Univ. Press, 1971.

\bibitem{BD2} F.~F. Bonsall and J. Duncan, \emph{Numerical Ranges II}, London Math. Soc. Lecture Note Ser. \textbf{10}, Cambridge Univ. Press, 1973.

\bibitem{CS1997} F.~Cabello S\'anchez, \href{https://matematicas.unex.es/\string~fcabello/files/printable/03.pdf}{\emph{Regards sur le probl\`eme des rotations de Mazur}}, Extracta Math. \textbf{12} (1997), no.~2, 97--116.

\bibitem{C} F. Cabello S\'anchez, \href{https://doi.org/10.1017/S0305004198002503}{\emph{Transitivity of M-spaces and Wood's conjecture}}, Math. Proc. Cambridge Philos. Soc. \textbf{124} (1998), 513--520.

\bibitem{CD} F. Cabello Sánchez, S. Dantas, V. Kadets, S. K. Kim, H. J. Lee, and M. Martín, \href{https://doi.org/10.1016/j.jmaa.2020.124046}{\emph{On Banach spaces whose group of isometries acts micro-transitively on the unit sphere}}, J. Math. Anal. Appl. \textbf{488} (2020), 124046.

\bibitem{CFR} F. Cabello S\'anchez, V. Ferenczi, and B. Randrianantoanina, \href{https://doi.org/10.1007/s40863-021-00234-3}{\emph{On Mazur rotations problem and its multidimensional versions}}, S\~ao Paulo J. Math. Sci. \textbf{16} (2022), 406--458.

\bibitem{DR} S.~J. Dilworth and B.~Randrianantoanina, \doi{10.1016/j.jfa.2014.11.021}{\emph{On an isomorphic Banach--Mazur rotation problem and maximal norms in Banach spaces}}, J. Funct. Anal. \textbf{268} (2015), 1587--1611.

\bibitem{DKL} L. Drewnowski, A. Kami\'nska, and P.-K. Lin, \doi{10.1006/jmaa.1997.5197}{On multipliers and \(L\)- and \(M\)-projections in Banach lattices and K\"othe function spaces}, J. Math. Anal. Appl. \textbf{206} (1997), 83--102.

\bibitem{FH} G.~D. Faulkner and J.~E. Huneycutt, Jr., \doi{10.2307/2043205}{Orthogonal decomposition of isometries in a Banach space}, Proc. Amer. Math. Soc. \textbf{69} (1978), no.~1, 125--128.

\bibitem{FR} V.~Ferenczi and C.~Rosendal, \doi{10.1215/00127094-2322898}{\emph{On isometry groups and maximal symmetry}}, Duke Math. J. \textbf{162} (2013), 1771--1831.

\bibitem{FJI} R.~J. Fleming and J.~E. Jamison, \emph{Isometries on Banach Spaces. Vol.~I. Function Spaces}, Chapman \& Hall/CRC, Boca Raton, 2003.

\bibitem{FJII} R.~J. Fleming and J.~E. Jamison, \emph{Isometries on Banach Spaces. Vol.~II. Vector-Valued Function Spaces}, Chapman \& Hall/CRC, Boca Raton, 2008.

\bibitem{Fl} P.~Flinn, \emph{On a theorem of N.~J. Kalton and G.~V. Wood concerning 1-complemented subspaces of spaces having an orthonormal basis}, Texas Functional Analysis Seminar, 1983--1984, Longhorn Notes, University of Texas, Austin, 135--144.

\bibitem{GJK} P. Greim, J.~E. Jamison, and A. Kami\'nska, \doi{10.1017/S0305004100072753}{\emph{Almost transitivity of some function spaces}}, Math. Proc. Cambridge Philos. Soc. \textbf{116} (1994), 475--488.

\bibitem{JL} W.~B. Johnson and J. Lindenstrauss, \emph{Basic concepts in the geometry of Banach spaces}, Handbook of the Geometry of Banach Spaces, vol.~1, North-Holland, Amsterdam, 2001, 1--84.

\bibitem{JvN} P. Jordan and J. von Neumann, \href{https://doi.org/10.2307/1968653}{\emph{On inner products in linear, metric spaces}}, Ann. of Math. (2) \textbf{36} (1935), 719--723.

\bibitem{K84} N.~J. Kalton, \href{https://kaltonmemorial.missouri.edu/assets/docs/iumj1984a.pdf}{\emph{Representations of operators between function spaces}}, Indiana Univ. Math. J. \textbf{33} (1984), 639--665.\newline
Available at \url{https://kaltonmemorial.missouri.edu/assets/docs/iumj1984a.pdf}

\bibitem{K93} N.~J. Kalton, \href{https://kaltonmemorial.missouri.edu/assets/docs/mams1993.pdf}{\emph{Lattice structures on Banach spaces}}, Mem. Amer. Math. Soc. \textbf{103} (1993), no.~493.\newline
Available at \url{https://kaltonmemorial.missouri.edu/assets/docs/mams1993.pdf}

\bibitem{K} N. J. Kalton, \doi{10.1112/jlms/jds024}{\emph{Hermitian operators on complex Banach lattices and a problem of Garth Dales}}, J. London Math. Soc. (2) \textbf{86} (2012), 641--656.\newline
Available at \url{https://kaltonmemorial.missouri.edu/assets/docs/jlms2012.pdf}

\bibitem{KRnote} N.~J. Kalton and B.~Randrianantoanina, \href{https://kaltonmemorial.missouri.edu/assets/docs/crasp1993.pdf}{\emph{Isometries on rearrangement-invariant spaces}}, C. R. Acad. Sci. Paris S\'er. I Math. \textbf{316} (1993), 351--355.\newline
Available at \url{https://kaltonmemorial.missouri.edu/assets/docs/crasp1993.pdf}

\bibitem{KR} N.~J. Kalton and B.~Randrianantoanina, \href{https://doi.org/10.1093/qmath/45.3.301}{\emph{Surjective isometries on rearrangement-invariant spaces}}, Quart. J. Math. Oxford (2) \textbf{45} (1994), 301--327.\newline
Available at \url{https://kaltonmemorial.missouri.edu/assets/docs/qjm1994.pdf}

\bibitem{KW} N. J. Kalton and G. V. Wood, \doi{10.1017/S0305004100052506}{\emph{Orthonormal systems in Banach spaces and their applications}}, Math. Proc. Cambridge Philos. Soc. \textbf{79} (1976), 493--510.\newline
Available at \url{https://kaltonmemorial.missouri.edu/assets/docs/mcps1976.pdf}

\bibitem{KLMM} S.~K. Kim, H.~J. Lee, M. Mart\'in, and J. Mer\'i, \doi{10.1017/prm.2018.75}{\emph{On a second numerical index for Banach spaces}}, Proc. Roy. Soc. Edinburgh Sect. A \textbf{150} (2020), 1003--1051.

\bibitem{LT} J. Lindenstrauss and L. Tzafriri, \emph{Classical Banach Spaces II. Function Spaces}, Springer-Verlag, Berlin, 1979.

\bibitem{L1} G. Lumer, \doi{10.1090/S0002-9947-1961-0133024-2}{Semi-inner-product spaces}, Trans. Amer. Math. Soc. \textbf{100} (1961), 29--43.

\bibitem{L2} G. Lumer, \doi{10.5802/aif.132}{\emph{On the isometries of reflexive Orlicz spaces}}, Ann. Inst. Fourier (Grenoble) \textbf{13} (1963), no.~1, 99--109.

\bibitem{LP} G. Lumer and R.~S. Phillips, \doi{10.2140/pjm.1961.11.679}{Dissipative operators in a Banach space}, Pacific J. Math. \textbf{11} (1961), 679--698.

\bibitem{LZ} W.~A.~J. Luxemburg and A.~C. Zaanen, \emph{Riesz Spaces}, Vol.~I, North-Holland, Amsterdam, 1971.

\bibitem{Ma} M. Mart\'in, \doi{10.1016/j.jfa.2008.06.004}{The group of isometries of a Banach space and duality}, J. Funct. Anal. \textbf{255} (2008), 2966--2976.

\bibitem{MaNotes} M. Mart\'in, \href{https://www.ugr.es/\string~mmartins/Curriculum/Charlas/2009-India-Notes(links).pdf}{\emph{Numerical range of operators, numerical index of Banach spaces, lush spaces, and Slicely Countably Determined Banach spaces}}, Lecture Notes, Indian Statistical Institute, Bangalore, June~5, 2009.\newline
Available at \url{https://www.ugr.es/~mmartins/Curriculum/Charlas/2009-India-Notes(links).pdf}

\bibitem{Maz} S. Mazur, \emph{Quelques propriétés caractéristiques des espaces euclidiens}, C. R. Acad. Sci. Paris \textbf{207} (1938), 761--764.

\bibitem{MU} S. Mazur and S. Ulam, \emph{Sur les transformations isométriques d'espaces vectoriels normés}, C. R. Acad. Sci. Paris \textbf{194} (1932), 946--948.

\bibitem{MN} P. Meyer-Nieberg, \doi{10.1007/978-3-642-76724-1}{\emph{Banach Lattices}}, Universitext, Springer, Berlin, 1991.

\bibitem{PeRo} A.~Pe\l czy\'nski and S.~Rolewicz, \emph{Best norms with respect to isometry groups in normed linear spaces}, International Congress of Mathematicians, Stockholm, 1962, \emph{Abstracts of Short Communications}, p.~104.

\bibitem{PR} M. Popov and B. Randrianantoanina, \doi{10.1515/9783110263343}{\emph{Narrow Operators on Function Spaces and Vector Lattices}}, De Gruyter Studies in Mathematics \textbf{45}, Berlin/Boston, 2013.

\bibitem{Diss} B. Randrianantoanina, \emph{Isometries of function spaces}, Ph.D. dissertation, University of Missouri--Columbia, 1993.

\bibitem{Ra} B. Randrianantoanina, \href{https://doi.org/10.1090/S0002-9939-1995-1273518-8}{\emph{Contractive projections in nonatomic function spaces}}, Proc. Amer. Math. Soc. \textbf{123} (1995), 1747--1750. 

\bibitem{real} B.~Randrianantoanina, \emph{On representation of isometries on real Banach lattices with applications to Mazur Rotation Problem}, preprint, December 30, 2026.

\bibitem{Lat} B.~Randrianantoanina, \emph{Lattice norms on Banach spaces isomorphic to a Hilbert space}, in final stages of  preparation.

\bibitem{Rol} S.~Rolewicz, \emph{Metric Linear Spaces}, 2nd ed., PWN, Warsaw, and D.~Reidel, Dordrecht, 1985.

\bibitem{Ro} H.~P. Rosenthal, \doi{10.1007/BFb0074702}{The Lie algebra of a Banach space}, in \emph{Banach Spaces} (Columbia, MO, 1984), Lecture Notes in Math. \textbf{1166}, Springer, 1985, 129--157.

\bibitem{FHS} H.~P. Rosenthal, \href{https://msp.org/pjm/1986/124-2/pjm-v124-n2-p11-s.pdf}{\emph{Functional Hilbertian sums}}, Pacific J. Math. \textbf{124} (1986), 417--467.

\bibitem{Sch} A.~R. Schep, \href{https://www.theta.ro/jot/archive/1980-003-002/1980-003-002-003.pdf}{Positive diagonal and triangular operators}, J. Operator Theory \textbf{3} (1980), 165--178.

\bibitem{TE} L.~N. Trefethen and M. Embree, \emph{Spectra and Pseudospectra}, Princeton Univ. Press, 2005.

\bibitem{Za} A.~C. Zaanen, \doi{10.1016/0021-9045(75)90052-0}{Examples of orthomorphisms}, J. Approx. Theory \textbf{13} (1975), 192--204.

\end{thebibliography}
\end{document}